\documentclass[a4paper,fleqn]{cas-sc}

\usepackage[authoryear,longnamesfirst]{natbib}
\usepackage{tikz}
\usetikzlibrary{decorations.pathreplacing,positioning}
\usepackage{placeins}
\usepackage{algorithm}
\usepackage{algpseudocode}
\usepackage{bm}
\ExplSyntaxOn
\keys_define:nn { cas / fig } { unknown .code:n = \tl_set:Nx \l_fig_pos_tl { \l_keys_key_str } }
\cs_set:Npn \__first_footerline: { \group_begin: \small \sffamily \__short_authors: \group_end: }
\ExplSyntaxOff

\newtheorem{theorem}{Theorem}[section]
\newtheorem{lemma}[theorem]{Lemma}
\newtheorem{proposition}[theorem]{Proposition}

\newproof{proof}{Proof}
\newdefinition{remark}[theorem]{Remark}

\AtBeginDocument{}


\begin{document}
\let\WriteBookmarks\relax

\shorttitle{Block preconditioners for gated extreme learning machines}
\shortauthors{Davide Elia De Falco, Francesco Calabrò, Victorita Dolean}

\title [mode = title]{Sparse by design: block preconditioners for gated extreme learning machines}

\author[1]{{Davide Elia} {De Falco}}
\ead{de.defalco@ssmeridionale.it}
\credit{Software, Investigation, Validation, Visualization, Writing -- original draft}
\affiliation[1]{organization={Scuola Superiore Meridionale},
            city={Naples},
            country={Italy}}

\author[1,2]{Francesco Calabrò}
\cormark[1]
\ead{calabro@unina.it}
\credit{Conceptualization, Supervision, Writing -- review \& editing}
\affiliation[2]{organization={Università degli Studi di Napoli ``Federico II''},
            city={Naples},
            country={Italy}}

\author[3]{Victorita Dolean}
\ead{v.dolean.maini@tue.nl}
\credit{Conceptualization, Methodology, Formal analysis, Writing -- review \& editing}
\affiliation[3]{organization={Eindhoven University of Technology},
            city={Eindhoven},
            country={The Netherlands}}

\cortext[1]{Corresponding author}

\begin{abstract}
Extreme learning machines (ELMs) reduce the training of a physics-informed network for a linear differential problem to a single linear least-squares problem. The resulting matrix is dense and ill-conditioned, hence difficult to solve: a dense factorization costs the cube of the number of features, and iterative solvers stall. In this work, we show that multiplying the neurons by the functions of a flat-top partition of unity, called gates, makes the feature matrix sparse, and that its blocks naturally supply the preconditioners. Moreover, on uniform cells, in any dimension and for any activation, every block of the Gram matrices of the features and of their derivatives is a power of the cell size times one of finitely many reference blocks, which in one dimension form a block-Toeplitz matrix. We further analyse preconditioners built from local singular value decompositions. We show that plateau blocks bound the spectrum from below; block Jacobi bounds it from above and makes the preconditioned normal equations banded, so that they are solved directly at linear cost; an additive Schwarz method on overlapping {patches} of gates has a condition-number bound that is computed once from {reference configurations} and holds for every number of cells. Gating does not systematically improve accuracy; what it provides is a better structure and a natural preconditioner to accelerate the computations.
\end{abstract}


\maketitle

\section{Introduction}\label{sec:intro}

Neural networks are now a common tool for partial differential equations (PDEs). Physics-Informed Neural Networks (PINNs) \citep{RaissiPerdikarisKarniadakis2019} train all weights by minimizing the residual at collocation points, a nonconvex problem whose accuracy is often limited by the optimizer rather than by the network. Extreme Learning Machines (ELMs) \citep{HuangZhuSiew2006} draw the weights and biases of the hidden layer at random and compute only the output weights, so that for a linear PDE training is a single linear least-squares problem: the physics-informed ELM (PIELM) of \citet{DwivediSrinivasan2020}. ELMs have been applied to elliptic problems with sharp gradients \citep{CalabroFabianiSiettos2021} and compared with finite elements \citep{DongYang2022}; their convergence \citep{DeFalcoCalabroPragliola2024}, the exact imposition of boundary conditions \citep{DeFalcoSchiassiCalabro2026}, their generalization error \citep{SchiassiCalabroDeFlorioDeFalcoHuang2026} and their use in optimal control \citep{SchiassiCalabroDeFalco2024} have been studied.

The price paid is poor algebraic properties of the matrices. Random neurons that cover the same region are nearly linearly dependent, so the least-squares matrix is badly conditioned. It is usually solved by a dense SVD or QR factorization, at a cost cubic in the size of the problem, and without a preconditioner, LSQR \citep{PaigeSaunders1982} does not reach the accuracy of dense solvers in a reasonable number of iterations. A network spread over the whole domain also resolves local features poorly, since every neuron contributes everywhere and is hence not well suited to capture these features.

Domain decomposition addresses both difficulties \citep{HeinleinKlawonnLanserWeber2021}. XPINNs \citep{JagtapKarniadakis2020} and FBPINNs \citep{MoseleyMarkhamNissenMeyer2023}, with their multilevel version \citep{DoleanHeinleinMishraMoseley2024}, decompose PINNs; local ELMs \citep{DongLi2021}, distributed PIELMs \citep{DwivediParasharSrinivasan2021}, the random feature method with its partition of unity \citep{ChenChiEYang2022} and ELM-FBPINNs \citep{AndersonDoleanMoseleyPestana2026} decompose random-feature models. In these methods the decomposition shapes the approximation space, and the discrete problem is still solved as a whole. In numerical analysis, domain decomposition is above all a way to build preconditioners \citep{ToselliWidlund2005,DoleanJolivetNataf2015}: overlapping Schwarz methods with a coarse space converge independently of the number of subdomains \citep{Nicolaides1987,SpillaneEtAl2014}, and their algebraic versions precondition the normal equations of least-squares problems \citep{AlDaasJolivetScott2022}. Partition-of-unity methods \citep{MelenkBabuska1996,GriebelSchweitzer2000} bridge the two worlds, and with a flat-top partition of unity the local bases can be stabilized patch by patch \citep{GriebelSchweitzer2000,Schweitzer2011}.

The conditioning of random-feature least-squares problems has been studied from several angles. The singular values of random feature matrices decay quickly \citep{ChenSchaeffer2024}, and in one dimension a partition of unity mitigates this decay \citep{MingYu2025}. The least-squares problems have been solved in high precision \citep{ChenESun2024}, preconditioned by randomized sketches \citep{ChenTan2024} in the spirit of Blendenpik \citep{AvronMaymounkovToledo2010} and LSRN \citep{MengSaundersMahoney2014}, which do not use the structure of the features, and made well conditioned by filtering the local features \citep{vanBeekDoleanMoseley2026}. The closest work to ours is that of \citet{ShangHeinleinMishraWang2025}, who glue independent local random networks with smooth windows, reduce each local basis by PCA, and apply one-level Schwarz preconditioners to the normal equations; their iteration counts grow with the number of subdomains, and a coarse space is left for future work. Gated networks with ReLU activations and hat-function gates were used by \citet{Dolean2026SpectralBias} to explain, through the block-Toeplitz symbol of the Gram matrix, how gating changes the spectral bias of gradient descent, and \citet{MelchersDoleanAbdelmalik2026} study when a neural operator can replace the coarse solve of a two-level preconditioner.

In this work, we study an ELM whose neurons are multiplied by the functions of a flat-top partition of unity, which we call gates. Every cell of a mesh carries one gate and the same stencil of $M$ random neurons, rescaled to the cell, and optionally a gated bias and skip connection. This gated ELM is a single network, and a partition-of-unity method whose local spaces are spanned by random neurons. Its feature matrix is block-sparse, and its blocks inspire the construction of the preconditioners: for ELMs, localization is first of all a device of linear algebra. The proposed framework holds in any dimension; the constants of the bounds are computed in closed form in one dimension, where most experiments can be extensively carried out, and a two-dimensional example illustrates the general case. Our contributions are the following.
\begin{itemize}
  \item \emph{Sparsity by design.} Each gate interacts only with its neighbours, and on uniform cells every block of the matrices of the function and of its derivatives is a power of the cell size times one of finitely many reference blocks, for any activation; in one dimension the matrices are block Toeplitz up to the end cells (Section~\ref{sec:fth}).
  \item \emph{Preconditioners built from the network.} Local SVDs of the columns of single gates or of overlapping patches of gates give one-level preconditioners without forming the normal equations, and the gated bias and skip connections provide, at no extra cost, the coarse space of a two-level preconditioner (Section~\ref{sec:bounds}).
  \item \emph{Computable bounds.} The flat tops bound the spectrum from below, block Jacobi bounds it from above and gives a direct solver that is banded in one dimension, and the two-level method has a condition-number bound that is computed from reference configurations and holds for every number of cells (Section~\ref{sec:bounds}).
  \item \emph{Accurate solutions with guarantees.} Thanks to the preconditioners, the gated ELM is solved faster to essentially the accuracy of a dense least-squares solve, by preconditioned LSQR or by a banded solve whose cost grows linearly with the number of cells, and the two-level bound guarantees a condition number independent of the number of cells (Section~\ref{sec:numerics}).
\end{itemize}
The experiments (Section~\ref{sec:numerics}) confirm the theory. To be noted that with the same neurons, the gated network is not systematically more accurate than the ungated one: its benefit is structural.

Section~\ref{sec:fth} introduces the gated ELM and the structure of its matrices, Section~\ref{sec:bounds} the preconditioners and their bounds, Section~\ref{sec:numerics} the experiments, including adaptive refinement, a boundary layer and a two-dimensional example, and Section~\ref{sec:conclusions} discusses the results. Appendix~\ref{app:structure} gives the one-dimensional computations and Appendix~\ref{app:tables} further results.

\section{Gated extreme learning machines and the structure of their matrices}\label{sec:fth}\label{sec:fth-problem}

We treat function approximation and differential equations in one framework. On a bounded domain $\Omega\subset\mathbb R^d$, here an interval or a box, let $\mathcal L$ be a linear differential operator of order $m$ and $F$ a given function. We look for an approximation $u_h$ that solves
\begin{equation}\label{eq:fth-problem}
  \min_{u_h}\ \|\mathcal Lu_h-F\|_{L^2(\Omega)}\quad\text{subject to the boundary conditions, if any.}
\end{equation}
Two instances are studied in this paper.
\begin{itemize}
  \item \emph{Function approximation} ($m=0$): $\mathcal L=I$ and $F=f$, a given target, without boundary conditions. This is an $L^2$ regression of $f$, called the \emph{regression problem} below.
  \item \emph{The Poisson problem} ($m=2$): $\mathcal L=-\Delta$ and $F=g$, with Dirichlet conditions,
  \begin{equation}\label{eq:fth-poisson}
    -\Delta u=g\quad\text{in }\Omega,\qquad u=u_D\quad\text{on }\partial\Omega .
  \end{equation}
  The residual is minimized in strong form. In one dimension, $\Omega=(a,b)$, the two boundary conditions are imposed exactly; in several dimensions they are imposed in the least-squares sense, by weighted boundary terms added to~\eqref{eq:fth-problem}.
\end{itemize}
A Ritz formulation of~\eqref{eq:fth-poisson} would minimize the energy $\tfrac12\|\nabla u_h\|^2-(g,u_h)$ instead, which involves the first derivatives ($m=1$). The analysis below covers $m=0,1,2$.

\paragraph{An introduction to ELMs.} 
An ELM is a network with one hidden layer,
\begin{equation}\label{eq:fth-elm}
  u_h(\mathbf x)=\sum_{j=1}^{n}\alpha_j\,\psi_j(\mathbf x),\qquad \psi_j(\mathbf x)=\sigma(\bm\omega_j\cdot\mathbf x+b_j),
\end{equation}
whose inner weights $\bm\omega_j\in\mathbb R^d$ and biases $b_j$ are drawn at random and then frozen \citep{HuangZhuSiew2006}. Only the output weights $\bm\alpha\in\mathbb R^n$ are computed, and $u_h$ is linear in them. With a quadrature rule $\{(\mathbf x_p,W_p)\}$ in place of the integral, problem~\eqref{eq:fth-problem} becomes the linear least-squares problem
\begin{equation}\label{eq:fth-lsq}
  \min_{\alpha\in\mathbb R^n}\|\mathbf{H}\bm\alpha-\mathbf{q}\|_2,\qquad H_{p,j}=\sqrt{W_p}\,(\mathcal L\psi_j)(\mathbf x_p),\qquad q_p=\sqrt{W_p}\,F(\mathbf x_p),
\end{equation}
with the boundary conditions, if any, eliminated (Appendix~\ref{sec:fth-derivatives}) or added as weighted rows. For the Poisson problem this is the PIELM of \citet{DwivediSrinivasan2020}. When $\mathcal L$ is of order $m$ (the identity, the gradient, or the Laplacian up to sign), we write $\mathbf{H}^{(m)}$ for $\mathbf{H}$, and the normal matrix
\[
  \mathbf{G}^{(m)}=(\mathbf{H}^{(m)})^T\mathbf{H}^{(m)},\qquad G^{(m)}_{ij}\approx\int_\Omega(\mathcal L\psi_i)\cdot(\mathcal L\psi_j)\,dx,
\]
is the Gram matrix of the derivatives of order $m$ of the features.

A direct solve of the normal equations loses about $2\log_{10}\operatorname{cond}(\mathbf{H})$ digits, and the number of LSQR iterations grows with $\operatorname{cond}(\mathbf{H})$. For a global ELM, $\mathbf{H}$ is dense and very badly conditioned. The gated architecture below makes it sparse, and its blocks give preconditioners with provable bounds.

\subsection{Gated ELMs}\label{sec:fth-gated}\label{sec:fth-setting}

\begin{figure}[tbp]
\centering
\begin{tikzpicture}[x=1.05cm,y=1cm,>=latex,
  brace/.style={decorate,decoration={brace,amplitude=4pt,raise=1pt}},
  mbrace/.style={decorate,decoration={brace,mirror,amplitude=4pt,raise=1pt}}]
  \def\hg{1.5}
  \fill[orange!35] (-0.68,-0.32) rectangle (0.68,-0.08);
  \fill[blue!25]   (0.68,-0.32) rectangle (2.72,-0.08);
  \fill[orange!35] (2.72,-0.32) rectangle (4.08,-0.08);
  \fill[black!8]   (-2.5,-0.32) rectangle (-0.68,-0.08);
  \fill[black!8]   (4.08,-0.32) rectangle (5.9,-0.08);
  \node[font=\scriptsize] at (1.7,-0.2) {plateau};
  \node[font=\scriptsize] at (0,-0.2) {transition};
  \node[font=\scriptsize] at (3.4,-0.2) {transition};
  \fill[blue!10] (-0.68,0) -- (0.68,\hg) -- (2.72,\hg) -- (4.08,0) -- cycle;
  \draw[thick,black!45] (-2.5,\hg) -- (-0.68,\hg) -- (0.68,0);
  \draw[thick,black!45] (2.72,0) -- (4.08,\hg) -- (5.9,\hg);
  \draw[very thick,blue!70!black] (-0.68,0) -- (0.68,\hg) -- (2.72,\hg) -- (4.08,0);
  \node[blue!60!black] at (1.7,\hg-0.4) {$\varphi_k$};
  \node[black!55] at (-1.6,\hg-0.4) {$\varphi_{k-1}$};
  \node[black!55] at (5.0,\hg-0.4) {$\varphi_{k+1}$};
  \draw[->] (-2.6,0) -- (6.2,0) node[right] {$x$};
  \draw[brace] (-0.68,\hg+0.05) -- (0.68,\hg+0.05) node[midway,above=4pt,font=\small] {$\rho h$};
  \draw[brace] (2.72,\hg+0.05) -- (4.08,\hg+0.05) node[midway,above=4pt,font=\small] {$\rho h$};
  \draw[brace] (-0.68,\hg+0.7) -- (4.08,\hg+0.7) node[midway,above=4pt,font=\small] {support of $\varphi_k$, length $2R=(1+\rho)h$};
  \draw[mbrace] (0,-0.45) -- (3.4,-0.45) node[midway,below=4pt,font=\small] {cell $k$, length $h$, midpoint $m_k$};
  \foreach \p/\l in {0/\xi_k,3.4/\xi_{k+1}} \draw (\p,0.06) -- (\p,-0.06);
  \foreach \c in {0.35,1.25,2.3,3.05} \fill[red!70!black] (\c,0) circle (1.6pt);
  \node[red!70!black,font=\scriptsize,anchor=south] at (2.3,0.05) {$m_k+\tau_iR$};
  \begin{scope}[yshift=-3.0cm,xshift=0cm]
    \fill[blue!10] (-0.68,0) -- (0.68,\hg*0.7) -- (2.72,\hg*0.7) -- (4.08,0) -- cycle;
    \draw[very thick,blue!70!black] (-0.68,0) -- (0.68,\hg*0.7) -- (2.72,\hg*0.7) -- (4.08,0);
    \draw[->] (-1.2,0) -- (4.8,0) node[right] {$y$};
    \foreach \p/\l in {-0.68/-1,0.68/-\gamma,1.7/0,2.72/\gamma,4.08/1} \draw (\p,0.06) -- (\p,-0.06) node[below,font=\small] {$\l$};
    \node[blue!60!black] at (1.7,\hg*0.7+0.25) {$\hat\varphi$, the same for every cell and every $h$};
  \end{scope}
  \draw[->,thick,black!60] (5.3,-0.6) to[bend left=25] node[right,font=\small,align=left] {$y=(x-m_k)/R$} (5.3,-2.6);
\end{tikzpicture}
\caption{A gate and its neighbours in one dimension ($\rho=0.4$). Top: in the physical variable, the gate $\varphi_k$ is 1 on its plateau and overlaps with $\varphi_{k\pm1}$ on the transitions; the dots are the centres of its neurons. Bottom: in the reference variable $y$ all gates are the same function $\hat\varphi$, with plateau $|y|\le\gamma$, $\gamma=(1-\rho)/(1+\rho)$.}
\label{fig:fth-notation}
\end{figure}
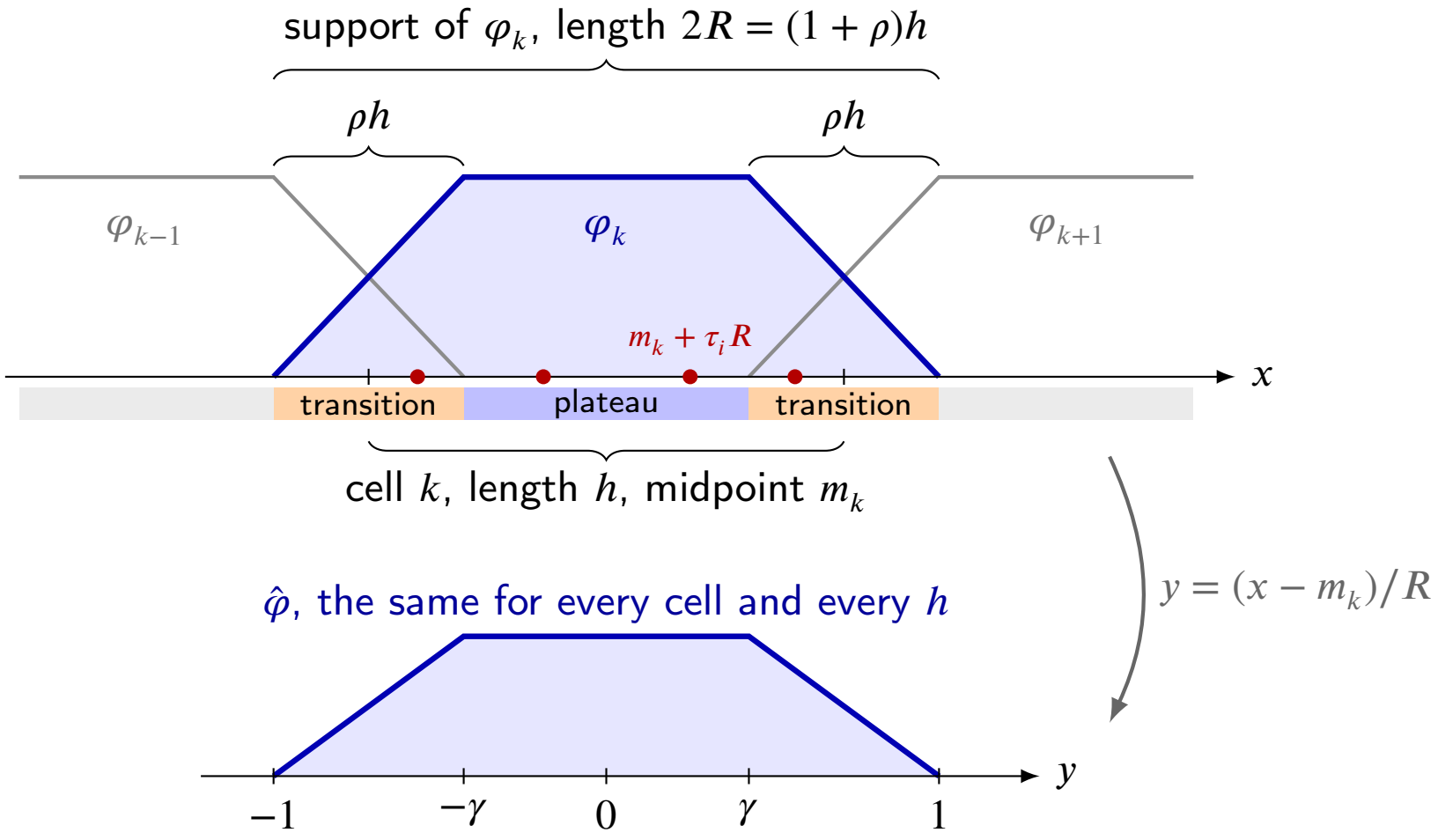

A gated ELM places the same small network on every cell of a mesh and multiplies it by a function called a gate. For simplicity, we describe it here in one dimension (Figure~\ref{fig:fth-notation}); on a tensor grid everything is a product of one-dimensional objects. Table~\ref{tab:fth-notation} summarises the notations.

\paragraph{Definition of Gates.} Split $(a,b)$ into $K$ cells of size $h$, with midpoints $m_k$. The gate $\varphi_k$ of cell $k$ is equal to 1 on a plateau inside the cell and decreases to 0 across transitions of width $\rho h$, $0<\rho\le1$, centred at the cell ends, where it overlaps with its neighbour. The gates add up to 1: they form a flat-top partition of unity. A gate has support $[m_k-R,m_k+R]$, $R=(1+\rho)h/2$, and in the reference coordinate $y=(x-m_k)/R\in[-1,1]$ all gates are the same function $\hat\varphi$ (Appendix~\ref{app:structure}), except the first and the last, which stay equal to 1 up to the boundary. We choose the ramps to be linear for the regression problem and cosine for the Poisson problem, since the gates must be $C^{m-1}$ for the derivatives to be defined. In $d$ dimensions the gates are products of one-dimensional gates, and $\mathbf y\in[-1,1]^d$. The analysis uses only three properties of the gates: they add up to 1, each is the only active gate on its plateau, and on uniform cells they are rescaled copies of finitely many reference gates.

\paragraph{Neurons.} Every gate contains the same $M$ neurons, drawn once on the reference cell, with centres $\bm\tau_i\in(-1,1)^d$ and weights $\bm\omega_i\in\mathbb R^d$:
\begin{equation}\label{eq:fth-reference}
  \psi_{k,i}(\mathbf x)=\hat\psi_i\Bigl(\frac{\mathbf x-\mathbf m_k}{R}\Bigr),\qquad \hat\psi_i(\mathbf y)=\hat\varphi(\mathbf y)\,\sigma\bigl(\bm\omega_i\cdot(\mathbf y-\bm\tau_i)\bigr),\qquad i=1,\dots,M .
\end{equation}
The network is then $u_h(\mathbf x)=\sum_k\varphi_k(\mathbf x)\,v_k(\mathbf y)$, with the same small network $v_k(\mathbf y)=\sum_i\alpha_{k,i}\,\sigma(\bm\omega_i\cdot(\mathbf y-\bm\tau_i))$, rescaled to every cell, and an arbitrary activation $\sigma$. We write $\bm\psi_k$ for the vector of the functions of gate $k$ and $\bm\alpha_k$ for their coefficients.

\paragraph{Bias and skip connections.}\label{sec:fth-affine} Optionally, every gate also carries $\varphi_k$ and $\varphi_ky_l$, $l=1,\dots,d$, which add an affine function of $y$ to $v_k$ (at a Dirichlet end in one dimension, only the combination that vanishes at the boundary). The network then reproduces affine functions exactly; it is a partition-of-unity method with local linear spaces enriched by random neurons in the spirit of the classical works by \citep{MelenkBabuska1996, GriebelSchweitzer2000}. The bias and skip connections improve the accuracy by up to four orders of magnitude for the regression problem and six for the Poisson problem (Section~\ref{sec:num-accuracy}), and they provide the coarse space of Section~\ref{sec:fth-coarse}. Everything below holds with $M+d+1$ functions per gate.

A gate overlaps only with its neighbours, two in one dimension and $3^d-1$ on a tensor grid. Each column of $\mathbf{H}$ is therefore nonzero only on the support of its gate, and $\mathbf{G}^{(m)}$ is block sparse: block tridiagonal in one dimension, with a $3^d$-point block stencil in $d$ dimensions.

\begin{table}[tbp]
\centering
\footnotesize
\caption{Notation.}\label{tab:fth-notation}
\begin{tabular}{@{}ll@{}}
\toprule
$d$; $K$, $h$, $m_k$ & dimension; cells (per direction), cell size, midpoint of cell $k$\\
$\rho$, $R=(1+\rho)h/2$ & relative transition width; half-width of the support of a gate\\
$\mathbf y=(\mathbf x-\mathbf m_k)/R$ & reference coordinate of cell $k$\\
$\varphi_k$, $\hat\varphi$ & gate of cell $k$; reference gate\\
$M$, $\bm\tau_i$, $\bm\omega_i$, $\sigma$ & neurons per gate; their centres and weights on the reference cell; activation\\
$\bm\psi_k$, $\bm\alpha_k$ & functions of gate $k$~\eqref{eq:fth-reference}, with bias and skip if used; their coefficients\\
$m$; $\mathbf{H}^{(m)}$, $\mathbf{G}^{(m)}$ & order of $\mathcal L$; feature matrix~\eqref{eq:fth-lsq}; Gram matrix\\
$a(\bm\alpha)=\|\mathbf{H}\bm\alpha\|^2$ & energy of the coefficients $\bm\alpha$\\
$\mathbf{P}$; $N_c$ & preconditioner; number of colour classes of the local spaces (Section~\ref{sec:bounds})\\
\bottomrule
\end{tabular}
\end{table}

\subsection{Structure of the gated matrices}\label{sec:structure}

\begin{figure}[tbp]
\centering
\includegraphics[width=\linewidth]{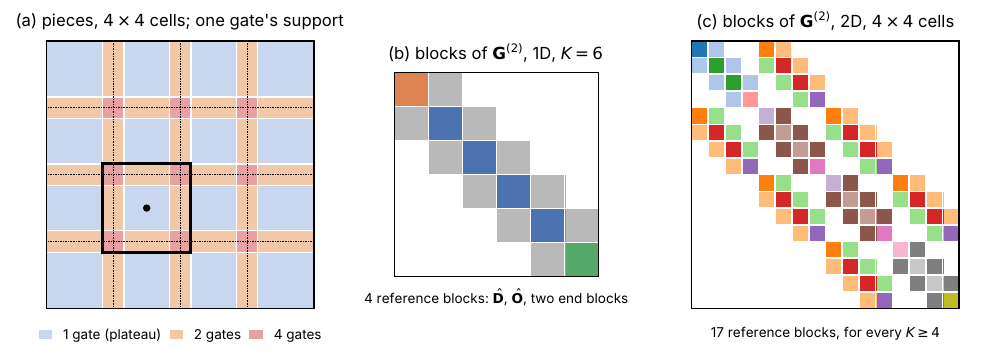}
\caption{Structure of the gated matrices ($\rho=0.32$, cosine ramps). (a) The pieces of a $4\times4$ grid, coloured by the number of active gates, and the support of one gate (black), which overlaps with its eight neighbours. (b), (c) The nonzero blocks of $\mathbf{G}^{(2)}$, coloured by reference block: in one dimension ($K=6$, no boundary conditions) the interior diagonal block $\hat{\mathbf D}$, the off-diagonal blocks $\hat{\mathbf O}$ and $\hat{\mathbf O}^T$ (grey) and the two end blocks (Theorem~\ref{thm:fth-G}); in two dimensions ($4\times4$ cells, Dirichlet rows weighted as in Proposition~\ref{prop:fth-scaling}) 17 distinct blocks, the same 17 for every $K\ge4$.}\label{fig:fth-structure}
\end{figure}

The matrices are assembled as in finite elements. $\Omega$ is cut into pieces on which a fixed set of gates is active: one gate on a plateau, two on a transition in one dimension and up to $2^d$ on a tensor grid (Figure~\ref{fig:fth-structure}(a)). Each piece contributes a small matrix, and on uniform cells each piece is a rescaled copy of one of a few reference pieces.

\begin{proposition}[reference blocks]\label{prop:fth-scaling}\label{sec:structure-scaling}
Let the cells be uniform, with the same reference functions and the same reference quadrature rule on every cell, and let $\mathcal L$ have order $m$ and no lower-order terms. Then there are finitely many matrices $\hat{\mathbf G}^{(m)}_c$, independent of $h$ and $K$, such that every block of $\mathbf{G}^{(m)}$ is
\[
  \mathbf{G}^{(m)}_{kl}=R^{\,d-2m}\,\hat{\mathbf G}^{(m)}_{c(k,l)},
\]
where $c(k,l)$ is the configuration of the two gates: their relative position and the parts of $\partial\Omega$ they touch. The same holds with Dirichlet rows weighted by $\eta R^{1-2m}$, $\eta$ fixed.
\end{proposition}

\begin{proof} Under $\mathbf x=\mathbf m_k+R\mathbf y$, $d\mathbf x=R^d\,d\mathbf y$ and every derivative of order $m$ brings $R^{-m}$, so an integral of the product of two features over a piece is $R^{d-2m}$ times an integral over a reference piece. A boundary integral brings $R^{d-1}$ and no derivative, which the weight turns into $R^{d-2m}$. \hfill$\square$
\end{proof}

Hence $\operatorname{cond}(\mathbf{G}^{(m)})$ depends on $h$ only through $K$, and every local quantity of Section~\ref{sec:bounds} (local SVDs, local energies, the constants of the bounds) is computed once, on the reference configurations. Figure~\ref{fig:fth-structure} shows them: 4 reference blocks in one dimension and 17 in two. Operators that combine several orders, such as $-\varepsilon\Delta+\mathbf b\cdot\nabla$, are not covered: their reference blocks depend on the cell P\'eclet number (Section~\ref{sec:num-bl}). On non-uniform cells, the local quantities depend only on the ratios of the sizes of neighbouring cells (Remark~\ref{rem:nonuniform}).

In one dimension the reference blocks are explicit integrals over plateaus, transitions and end pieces (Appendix~\ref{app:structure}), and $\mathbf{G}^{(m)}$ has a closed form.

\begin{theorem}[structure in one dimension]\label{thm:fth-G}\label{thm:fth-Gm}
Let $d=1$ and the cells be uniform. For every order $m$,
\begin{equation}\label{eq:fth-main}
  \mathbf{G}^{(m)}=R^{\,1-2m}\Bigl(\mathbf{T}_K\bigl(\hat{\mathbf D}^{(m)},\hat{\mathbf O}^{(m)}\bigr)+\mathbf{B}^{(m)}\Bigr),
\end{equation}
where $\mathbf{T}_K(\hat{\mathbf D},\hat{\mathbf O})$ is the block-tridiagonal block-Toeplitz matrix with diagonal blocks $\hat{\mathbf D}$ and off-diagonal blocks $\hat{\mathbf O}$ and $\hat{\mathbf O}^T$, and $\mathbf{B}^{(m)}$ is nonzero only in its first and last diagonal blocks. The blocks are given in Appendix~\ref{app:structure}; exact Dirichlet conditions add a correction of rank at most 2 at each end, independent of $h$ (Theorem~\ref{thm:fth-dirichlet}).
\end{theorem}

The theory of (generalized locally) Toeplitz sequences \citep{GaroniSerraCapizzano2017} describes the eigenvalues of $\mathbf{T}_K(\hat{\mathbf D},\hat{\mathbf O})$ through its symbol $\hat{\mathbf D}+e^{i\theta}\hat{\mathbf O}+e^{-i\theta}\hat{\mathbf O}^T$ (Section~\ref{sec:fth-single}). On a tensor grid the same assembly gives a multilevel block-Toeplitz matrix, which we do not write out; for gates that are not rescaled copies of a few reference gates there is no such structure, but the preconditioners of Section~\ref{sec:bounds} still apply.

\section{Block preconditioners and their bounds}\label{sec:bounds}

All preconditioners of this section are built using one methodology (Section~\ref{sec:fth-blocks}): a set of columns of $\mathbf{H}$, a \emph{local space}, is orthonormalized by its singular value decomposition, and the local spaces together form a preconditioner of additive Schwarz type. They only differ in two choices: which columns form a local space (one gate, an overlapping patch of gates, or the coarse functions) and which rows are used to normalize it (the whole support of the gates, or only their plateaus). Lemma~\ref{lem:fth-frame} gives the two tools for the bounds: an upper bound on the spectrum, which follows from sparsity alone, and a lower bound, which needs a stable splitting of every coefficient vector among the local spaces and is the real issue, as for classical Schwarz preconditioners. Non-overlapping local spaces, based on one gate each (Section~\ref{sec:fth-single}), give the upper bound for free but no lower bound; normalizing the same gate on its plateau instead gives the lower bound but no upper bound. Overlapping patches of gates (Section~\ref{sec:fth-pairs}) leave room for a stable splitting, and give both bounds for the regression problem ($m=0$); when the loss contains derivatives ($m\ge1$), as for the Poisson problem, the splitting is stable only with the addition of a coarse space (Section~\ref{sec:fth-coarse}). Table~\ref{tab:bounds-summary} summarizes the four preconditioners and predicted results. The bounds hold in any dimension, and their constants are computed explicitly in one dimension. Throughout, $\mathbf{H}=\mathbf{H}^{(m)}$ has $n$ columns and includes the boundary conditions, $\mathbf{G}=\mathbf{H}^T\mathbf{H}$, and $a(\bm\alpha)=\|\mathbf{H}\bm\alpha\|^2$ is the energy of the coefficients $\bm\alpha$.

\begin{table}[tbp]
\centering
\footnotesize
\caption{The block preconditioners of Section~\ref{sec:bounds}: the two choices of the recipe and the bound that each guarantees; $\lambda$ denotes the nonzero eigenvalues of $\mathbf{P}^T\mathbf{G}\mathbf{P}$, $N_c$ the number of colour classes of the patches ($N_c=3$ in one dimension, $3^d$ in general).}\label{tab:bounds-summary}
\begin{tabular}{@{}llllll@{}}
\toprule
preconditioner & local space & rows & guaranteed bound & from & result\\
\midrule
block Jacobi (support blocks) & one gate & support & $\lambda\le2^d$ & Lemma~\ref{lem:fth-frame}(i) & Sec.~\ref{sec:fth-single}\\
plateau blocks & one gate & plateau & $\lambda\ge1$ & row splitting & Rem.~\ref{prop:fth-plateau}\\
one-level additive Schwarz & patch of gates & support & $C^{-1}\le\lambda\le N_c$ & Lemma~\ref{lem:fth-frame}(i), (ii) & Thm.~\ref{thm:fth-pairs}\\
two-level additive Schwarz & patch + coarse & support & $(\beta+C)^{-1}\le\lambda\le N_c+1$ & Lemma~\ref{lem:fth-frame}(i), (ii) & Thm.~\ref{thm:fth-coarse}\\
\bottomrule
\end{tabular}
\end{table}

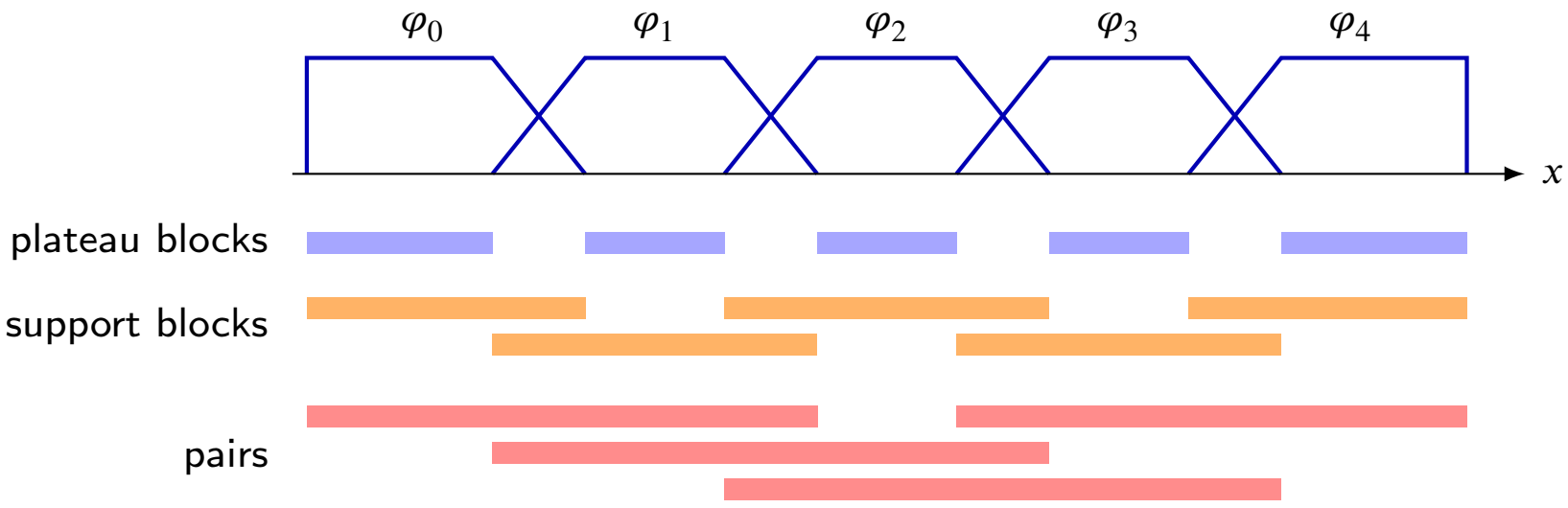
\begin{figure}[tbp]
\centering
\begin{tikzpicture}[x=1.0cm,y=1cm,>=latex,font=\footnotesize]
  \foreach \k in {0,...,4} {
    \pgfmathsetmacro{\l}{max(0,1.6*\k-0.32)}
    \pgfmathsetmacro{\r}{min(8,1.6*\k+1.92)}
    \pgfmathsetmacro{\pl}{\k==0 ? 0 : 1.6*\k+0.32}
    \pgfmathsetmacro{\pr}{\k==4 ? 8 : 1.6*\k+1.28}
    \draw[thick,blue!70!black] (\l,0) -- (\pl,0.8) -- (\pr,0.8) -- (\r,0);
    \node[above] at (1.6*\k+0.8,0.8) {$\varphi_{\k}$};
    \fill[blue!35] (\pl,-0.55) rectangle (\pr,-0.4);
    \pgfmathsetmacro{\ys}{mod(\k,2)==0 ? -1.0 : -1.25}
    \fill[orange!60] (\l,\ys) rectangle (\r,\ys+0.15);
  }
  \foreach \i in {0,...,3} {
    \pgfmathsetmacro{\l}{max(0,1.6*\i-0.32)}
    \pgfmathsetmacro{\r}{min(8,1.6*\i+3.52)}
    \pgfmathsetmacro{\yp}{-1.75-0.25*mod(\i,3)}
    \fill[red!45] (\l,\yp) rectangle (\r,\yp+0.15);
  }
  \draw[->] (-0.1,0) -- (8.4,0) node[right] {$x$};
  \node[anchor=east] at (-0.15,-0.47) {plateau blocks};
  \node[anchor=east] at (-0.15,-1.05) {support blocks};
  \node[anchor=east] at (-0.15,-1.95) {pairs};
\end{tikzpicture}
\caption{Local spaces of the preconditioners in one dimension, for $K=5$ gates: each bar is the region whose rows define one local SVD. Plateau blocks use the rows of a single plateau; support blocks the rows of a gate's support (neighbours overlap on a transition, so they form two classes); pairs the supports of two neighbouring gates, which overlap by a whole gate (three classes). The coarse space adds one more local space, spread over all gates.}
\label{fig:bounds-spaces}
\end{figure}

\subsection{Preconditioners construction from local singular value decompositions}\label{sec:fth-blocks}

Let the columns of $n\times n_j$ matrices $\bm{\mathcal R}_j^T$, $j=1,\dots,J$, span local spaces of coefficients. For a set of gates, $\bm{\mathcal R}_j$ restricts the coefficients to these gates, and $\mathbf{H}\bm{\mathcal R}_j^T$ are their columns. With the SVD $\mathbf{H}\bm{\mathcal R}_j^T=\mathbf{U}_j\bm\Sigma_j\mathbf{V}_j^T$, truncated at the (numerical) rank, set
\begin{equation}\label{eq:fth-P}
  \mathbf{P}=\bigl[\,\bm{\mathcal R}_1^T\mathbf{V}_1\bm\Sigma_1^{-1},\ \dots,\ \bm{\mathcal R}_J^T\mathbf{V}_J\bm\Sigma_J^{-1}\,\bigr],\qquad
  \mathbf{H}\mathbf{P}=\bigl[\,\mathbf{U}_1,\ \dots,\ \mathbf{U}_J\,\bigr].
\end{equation}
The least-squares problem~\eqref{eq:fth-lsq} becomes $\min_z\|\mathbf{H}\mathbf{P}\mathbf{z}-\mathbf{q}\|$, with $\bm\alpha=\mathbf{P}\mathbf{z}$, and if every column of $\mathbf{H}$ belongs to a local space, $\mathbf{H}\mathbf{P}$ and $\mathbf{H}$ have the same range. Within each local space, the columns of $\mathbf{H}\mathbf{P}$ are orthonormal, so
\[
  \mathbf{P}^T\mathbf{G}\mathbf{P}=\mathbf{I}+\mathbf{N},\qquad \mathbf{N}_{jl}=\mathbf{U}_j^T\mathbf{U}_l\ \ (j\ne l),\qquad \mathbf{N}_{jj}=0 .
\]
If the local spaces overlap, $\mathbf{H}\mathbf{P}$ has more columns than $\mathbf{H}$ and a null space, its redundancy. LSQR started from $\mathbf{z}=0$ stays in the range of $(\mathbf{H}\mathbf{P})^T$, so only the nonzero singular values matter, and $\operatorname{cond}(\mathbf{H}\mathbf{P})$ denotes the ratio of the largest to the smallest nonzero one. Since the nonzero eigenvalues of $\mathbf{P}^T\mathbf{G}\mathbf{P}$ are those of $\mathbf{P}\mathbf{P}^T\mathbf{G}$, and $\mathbf{P}\mathbf{P}^T=\sum_j\bm{\mathcal R}_j^T(\bm{\mathcal R}_j\mathbf{G}\bm{\mathcal R}_j^T)^{+}\bm{\mathcal R}_j$, LSQR on $\mathbf{H}\mathbf{P}$ applies the additive preconditioner $\mathbf{P}\mathbf{P}^T$ to the normal equations without forming $\mathbf{G}$. The local SVDs are independent of each other and involve only the rows of the supports of a few gates, so the set-up is a set of small dense factorizations, one per local space, and an LSQR iteration costs two sparse products with $\mathbf{H}$ and $\mathbf{P}$ (Algorithm~\ref{alg:blocksvd}). 

The bounds below rest on the abstract theory of additive Schwarz methods \citep[Chapter~2]{ToselliWidlund2005}, written for $\mathbf{P}^T\mathbf{G}\mathbf{P}$; the local energy forms are splittings of $\mathbf{H}^T\mathbf{H}$ by rows, as in algebraic domain decomposition for normal equations \citep{AlDaasJolivetScott2022}.

\begin{lemma}[frames from local SVDs]\label{lem:fth-frame}
Let $\mathbf{P}$ be as in~\eqref{eq:fth-P}.
\begin{enumerate}
  \item[(i)] If the local spaces split into $N_c$ classes, and $\mathbf{U}_j^T\mathbf{U}_l=0$ for any two different spaces $j,l$ of the same class, then $\lambda_{\max}(\mathbf{P}^T\mathbf{G}\mathbf{P})\le N_c$.
  \item[(ii)] If every $\bm\alpha$ is a sum $\bm\alpha=\sum_j\bm{\mathcal R}_j^T\mathbf{w}_j$ with $\sum_ja(\mathbf{w}_j)\le C\,a(\bm\alpha)$, then every nonzero eigenvalue of $\mathbf{P}^T\mathbf{G}\mathbf{P}$ is at least $C^{-1}$.
\end{enumerate}
Hence $\operatorname{cond}(\mathbf{H}\mathbf{P})\le\sqrt{C\,N_c}$.
\end{lemma}

\begin{proof} Split $\mathbf{z}=(\mathbf{z}_j)$ by local spaces, so that $\mathbf{H}\mathbf{P}\mathbf{z}=\sum_j\mathbf{U}_j\mathbf{z}_j$. (i) Within a class, the $\mathbf{U}_j$ have orthonormal columns and orthogonal ranges, so the sum over a class has squared norm $\sum\|\mathbf{z}_j\|^2$ over the class, and a sum of $N_c$ vectors has squared norm at most $N_c$ times the sum of their squared norms. (ii) An eigenvector $\mathbf{z}$ for a nonzero eigenvalue $\lambda$ lies in the range of $(\mathbf{H}\mathbf{P})^T$, so it has the smallest norm among all $\mathbf{z}'$ with $\mathbf{H}\mathbf{P}\mathbf{z}'=\mathbf{H}\mathbf{P}\mathbf{z}$. The decomposition of $\bm\alpha=\mathbf{P}\mathbf{z}$ gives such a $\mathbf{z}'$, with $\mathbf{z}'_j=\bm\Sigma_j\mathbf{V}_j^T\mathbf{w}_j$ and $\|\mathbf{z}'_j\|^2=a(\mathbf{w}_j)$. Hence $\|\mathbf{z}\|^2\le\sum_ja(\mathbf{w}_j)\le C\,a(\bm\alpha)=C\|\mathbf{H}\mathbf{P}\mathbf{z}\|^2=C\lambda\|\mathbf{z}\|^2$. \hfill$\square$
\end{proof}

The two parts of the lemma play different roles and rely on different arguments. Part (i) needs only the sparsity: local spaces whose supports do not overlap have no common rows, so their columns in $\mathbf{H}\mathbf{P}$ are orthogonal, and the upper bound is the number of colours needed to separate them. Part (ii) is the stable decomposition of Schwarz theory: the lower bound depends on how well every coefficient vector can be split among the local spaces, and the rest of this section is about this splitting. When the local spaces do not overlap, the splitting is unique; when they overlap, it can be chosen.

\begin{algorithm}[tbp]
\caption{Least squares with a block-SVD preconditioner}\label{alg:blocksvd}
\begin{algorithmic}[1]
\Require sparse feature matrix $\mathbf{H}$, data $\mathbf{q}$, local spaces $\bm{\mathcal R}_1,\dots,\bm{\mathcal R}_J$ (gates, patches, coarse space)
\For{$j=1,\dots,J$} \Comment{independent; rows of the supports of a few gates}
  \State $\mathbf{U}_j\bm\Sigma_j\mathbf{V}_j^T\gets$ SVD of $\mathbf{H}\bm{\mathcal R}_j^T$, truncated at the numerical rank
\EndFor
\State $\mathbf{P}\gets\bigl[\bm{\mathcal R}_1^T\mathbf{V}_1\bm\Sigma_1^{-1},\dots,\bm{\mathcal R}_J^T\mathbf{V}_J\bm\Sigma_J^{-1}\bigr]$ \Comment{block sparse}
\State $\mathbf{z}\gets\arg\min_z\|\mathbf{H}\mathbf{P}\mathbf{z}-\mathbf{q}\|$ by LSQR on $\mathbf{H}\mathbf{P}$, or, for the support blocks, by a sparse (banded in 1D) Cholesky factorization of $(\mathbf{H}\mathbf{P})^T\mathbf{H}\mathbf{P}=\mathbf{I}+\mathbf{N}$
\State \Return $\bm\alpha=\mathbf{P}\mathbf{z}$
\end{algorithmic}
\end{algorithm}

\subsection{Non-overlapping local spaces}\label{sec:fth-single}

\paragraph{Block Jacobi on the gates (support blocks).} This is the recipe with one gate per local space, normalized on its whole support. With $\mathbf{H}_k$ the columns of gate $k$ on the rows of its support and the SVD $\mathbf{H}_k=\mathbf{U}_k\bm\Sigma_k\mathbf{V}_k^T$,
\[
  \mathbf{P}_{\mathrm{support}}=\operatorname{blockdiag}_k\bigl(\mathbf{V}_k\bm\Sigma_k^{-1}\bigr),\qquad \bigl(\mathbf{H}_k\mathbf{V}_k\bm\Sigma_k^{-1}\bigr)^T\bigl(\mathbf{H}_k\mathbf{V}_k\bm\Sigma_k^{-1}\bigr)=\mathbf{I} :
\]
the functions of every gate are made orthonormal in the energy of its whole support. $\mathbf{P}_{\mathrm{support}}$ is square and $\mathbf{P}_{\mathrm{support}}\mathbf{P}_{\mathrm{support}}^T$ is block Jacobi on $\mathbf{G}$. Gates of the same colour in a colouring of the grid with $2^d$ colours (even and odd gates in one dimension) have disjoint supports, so Lemma~\ref{lem:fth-frame}(i) gives $\lambda_{\max}\le2^d$. In one dimension $\mathbf{N}$ couples only neighbouring gates. With $\mathbf{D}=\operatorname{blockdiag}(\mathbf{I},-\mathbf{I},\mathbf{I},-\mathbf{I},\dots)$, which flips the sign of every other gate, $\mathbf{D}(\mathbf{I}+\mathbf{N})\mathbf{D}=\mathbf{I}-\mathbf{N}$; since $\mathbf{D}$ is orthogonal, $\mathbf{I}+\mathbf{N}$ and $\mathbf{I}-\mathbf{N}$ have the same eigenvalues, so the spectrum of $\mathbf{N}$ is symmetric about 0 and that of $\mathbf{I}+\mathbf{N}$ about 1 (property A of block-tridiagonal matrices, \citealp{Young1971}). Hence $\lambda_{\max}=2-\lambda_{\min}$ and only $\lambda_{\min}$ is unknown:
\begin{equation}\label{eq:fth-cond-support}
  \operatorname{cond}(\mathbf{H}\mathbf{P}_{\mathrm{support}})^2=\frac{2-\lambda_{\min}}{\lambda_{\min}} .
\end{equation}
The smallest eigenvalue measures how far neighbouring gates can cancel on their shared transitions. Lemma~\ref{lem:fth-frame}(ii) doesn't give any useful insight in this case: without overlap the only splitting is $\mathbf{w}_k=\bm\alpha_k$, and the lemma reduces to the eigenvalue problem itself. Since $\mathbf{I}+\mathbf{N}$ has identity diagonal blocks and the sparsity of $\mathbf{G}$, the preconditioned normal equations can also be solved directly, by a banded Cholesky factorization in one dimension and a sparse one in general. Block Jacobi is thus not only a stepping stone: its direct solve is the fastest solver for the Poisson problem in Section~\ref{sec:num-solvers}, and its normalization is the first stage in designing the overlapping preconditioner based on the patches.

\begin{remark}[Plateau blocks: the benefit of flat tops]\label{prop:fth-plateau}\label{rem:fth-plateau}
Normalizing the same gate on fewer rows reverses the guarantee. With $\mathbf{H}^p_k$ the rows of $\mathbf{H}_k$ on the plateau of gate $k$, where only gate $k$ is active, and the SVD $\mathbf{H}^p_k=\mathbf{U}^p_k\bm\Sigma^p_k(\mathbf{V}^p_k)^T$, let
\[
  \mathbf{P}_{\mathrm{plateau}}=\operatorname{blockdiag}_k\bigl(\mathbf{V}^p_k(\bm\Sigma^p_k)^{-1}\bigr),\qquad \bigl(\mathbf{H}^p_k\mathbf{V}^p_k(\bm\Sigma^p_k)^{-1}\bigr)^T\bigl(\mathbf{H}^p_k\mathbf{V}^p_k(\bm\Sigma^p_k)^{-1}\bigr)=\mathbf{I} ,
\]
so that the functions of every gate are orthonormal in the energy of its plateau only. If they are linearly independent there, splitting the rows of $\mathbf{H}$ into those of the plateaus and the others gives
\[
  \mathbf{P}_{\mathrm{plateau}}^T\mathbf{G}\mathbf{P}_{\mathrm{plateau}}=\mathbf{I}+\mathbf{T},\qquad \mathbf{T}\succeq0,\qquad\text{so}\qquad\sigma_{\min}(\mathbf{H}\mathbf{P}_{\mathrm{plateau}})\ge1 ,
\]
the flat-top stability of partition-of-unity methods \citep{GriebelSchweitzer2000,Schweitzer2011}. The top of the spectrum is not controlled in this case. We use them only to show their benefit, a lower bound for free, a property which the patches below will exploit through the shares of the plateaus.
\end{remark}

\paragraph{Implementation.} The block Jacobi normalization is also the first step of the patches of Section~\ref{sec:fth-pairs}. In floating-point arithmetic, the columns of a single gate can be nearly dependent: e.g., for $M=32$ the support block of one gate in $\mathbf{H}$ has a condition number of about $10^{12}$. The local SVDs are therefore computed in two stages. The columns of every gate are first normalized by the SVD of its support block, truncated at its numerical rank (relative threshold $10^{-13}$); this gives $\mathbf{H}\mathbf{P}_{\mathrm{support}}$ below. The SVDs of patches of gates are then taken in these normalized coordinates, and the preconditioner is kept in factored form, $\mathbf{P}=\mathbf{P}_{\mathrm{support}}\mathbf{Q}$, with the frame $\mathbf{H}\mathbf{P}=(\mathbf{H}\mathbf{P}_{\mathrm{support}})\mathbf{Q}$. This is the same preconditioner as~\eqref{eq:fth-P}. Forming the product $\mathbf{P}_{\mathrm{support}}\mathbf{Q}$, or recomputing $\mathbf{H}\mathbf{P}$ from it, mixes the large entries of $\mathbf{P}_{\mathrm{support}}$ into the frame, destroys its exact redundancy, and slows LSQR down.

\subsection{Overlapping local spaces: one-level additive Schwarz on patches}\label{sec:fth-pairs}

\begin{figure}[tbp]
\centering
\includegraphics[width=\linewidth]{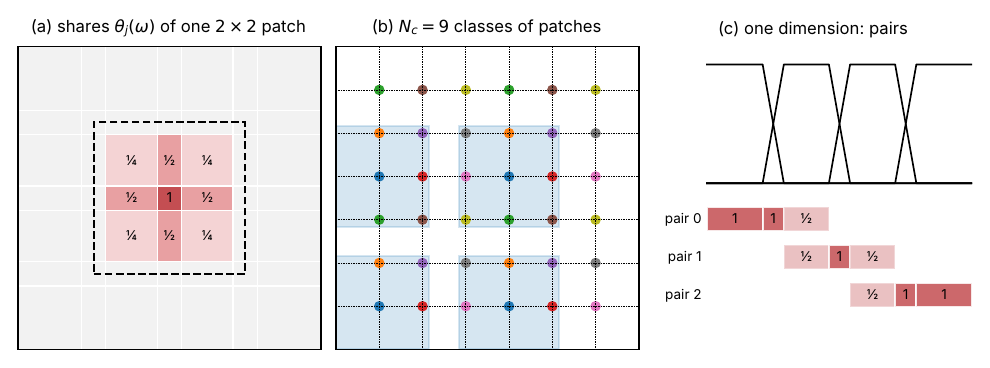}
\caption{Splitting of the energy among overlapping patches. (a) The shares $\theta_j(\omega)$ of one $2\times2$ patch (dashed: its four cells) on the pieces of a $4\times4$ grid: 1 on the corner piece where its four gates overlap, $\frac12$ on the four transitions between two of its gates, $\frac14$ on the four plateaus, 0 elsewhere. (b) The patches of a $7\times7$ grid, marked where their four gates meet and coloured by their class $(i\bmod3,\,j\bmod3)$; the supports of the patches of one class (shaded) do not overlap, so $N_c=9$.}\label{fig:fth-splitting}
\end{figure}

The idea of overlap makes Lemma~\ref{lem:fth-frame}(ii) really usable: a coefficient vector can be split among overlapping local spaces in many ways, and the split can be chosen stably in some case scenarios. The local spaces are now overlapping patches of neighbouring gates, normalized on their supports, chosen so that the gates active on any piece belong to at least one common patch: in one dimension the pairs $\{i,i+1\}$, which overlap by a whole gate (Figure~\ref{fig:bounds-spaces}); on a tensor grid the patches of $2^d$ gates. Patches whose supports do not overlap give rise to orthogonal matrix blocks: in one dimension, pairs $i$ and $j$ with $|i-j|\ge3$, so that the patches split into $N_c=3$ classes, and $N_c=3^d$ in general (Figure~\ref{fig:fth-splitting}(b)). The preconditioner $\mathbf{P}_{\mathrm{patches}}$ is the recipe~\eqref{eq:fth-P} with these local spaces: $\bm{\mathcal R}_j$ restricts the coefficients to the gates of patch $j$, and $\mathbf{H}\mathbf{P}_{\mathrm{patches}}$ is the frame made of the orthonormalized columns of all the patches (in one dimension we write $\mathbf{P}_{\mathrm{pairs}}$). Lemma~\ref{lem:fth-frame}(i) gives $\lambda_{\max}\le N_c$. The lower bound needs a stable splitting, which we build in two steps: the energy is split among the patches, then the coefficients.

\paragraph{Local energies.} The energy (i.e. the contribution to the loss function to be minimized) is split among the patches piece by piece: the energy of a piece $\omega$ is shared equally by the patches that contain all the gates active on $\omega$. With $\theta_j(\omega)$ the share of patch $j$ (zero if it does not contain these gates) and $\bm\alpha_k$ the coefficients of gate $k$,
\begin{equation}\label{eq:fth-split}
  a(\bm\alpha)=\sum_ja_j(\bm\alpha),\qquad
  a_j(\bm\alpha)=\sum_\omega\theta_j(\omega)\int_\omega\Bigl|\sum_k\bm\alpha_k^T\mathcal L\bm\psi_k\Bigr|^2dx ,
\end{equation}
where boundary rows count as pieces of $\partial\Omega$. Each $a_j$ depends only on the coefficients of patch $j$; in some sense, it plays the role of a local Neumann form when solving partial differential equations. On a tensor grid, away from the boundary, a piece on which $2^s$ gates are active lies in $2^{d-s}$ patches, each of which takes a fraction of $2^{s-d}$ of its energy (Figure~\ref{fig:fth-splitting}).

\paragraph{Splitting the coefficients.} A splitting of $\bm\alpha$ among the patches is given by linear maps $\mathbf{S}_{k,j}$, one for every gate $k$ and every patch $j$ that contains it, with $\sum_{j\ni k}\mathbf{S}_{k,j}=\mathbf{I}$: e.g. gate $k$ gives the part $\mathbf{S}_{k,j}\bm\alpha_k$ of its coefficients to patch $j$, and patch $j$ receives $\mathbf{w}_j=(\mathbf{S}_{k,j}\bm\alpha_k)_{k\in j}$, so that $\sum_j\bm{\mathcal R}_j^T\mathbf{w}_j=\bm\alpha$. Ideally, gate $k$ would give patch $j$ the share $\theta_j(\omega)$ of its function on every piece $\omega$, as the cut-off functions in the classical setting \citep[Chapter~3]{ToselliWidlund2005}. A good definition of the split would use the energies:
\[
  \mathbf{S}_{k,j}=\Bigl(\sum_\omega \mathbf{E}^\omega_k\Bigr)^{-1}\sum_\omega\theta_j(\omega)\,\mathbf{E}^\omega_k,
\]
with $\mathbf{E}^\omega_k$ the Gram matrix of the functions of gate $k$ on the piece $\omega$, in the energy of order $m$. In the normalized coordinates of the support blocks, they are a partition of unity whose weights are matrices, $0\preceq \mathbf{S}_{k,j}\preceq \mathbf{I}$. In one dimension $\mathbf{S}_{k,k}=\mathbf{E}^f_k+\tfrac12\mathbf{E}^p_k$, with $\mathbf{E}^p_k$ and $\mathbf{E}^f_k$ the Gram matrices on the plateau and the falling transition.

\begin{theorem}[one-level additive Schwarz]\label{thm:fth-pairs}
Let $\mathbf{S}_{k,j}$ be splitting maps as above, $\mathbf{w}_j$ the part of $\bm\alpha$ given to patch $j$, and
\[
  C=\max_j\ \sup\frac{a(\mathbf{w}_j)}{a_j(\bm\alpha)},
\]
with the supremum over the coefficients of the gates of patch $j$. Then the nonzero eigenvalues of $\mathbf{P}_{\mathrm{patches}}^T\mathbf{G}\mathbf{P}_{\mathrm{patches}}$ lie in $[C^{-1},N_c]$, so $\operatorname{cond}(\mathbf{H}\mathbf{P}_{\mathrm{patches}})\le\sqrt{N_cC}$; in one dimension, $\operatorname{cond}(\mathbf{H}\mathbf{P}_{\mathrm{pairs}})\le\sqrt{3C}$.
\end{theorem}

\begin{proof} Lemma~\ref{lem:fth-frame}: (i) with the $N_c$ classes; (ii) with $\sum_j\bm{\mathcal R}_j^T\mathbf{w}_j=\bm\alpha$ and $\sum_ja(\mathbf{w}_j)\le C\sum_ja_j(\bm\alpha)=C\,a(\bm\alpha)$ by~\eqref{eq:fth-split}. \hfill$\square$
\end{proof}

\paragraph{Interpretation.} The constant $C$ compares what a patch receives, $a(\mathbf{w}_j)$, with what it owns, $a_j(\bm\alpha)$; it would be 1 if the maps $\mathbf{S}_{k,j}$ were exact cut-offs. Each quotient involves a single patch, so $C$ is the largest eigenvalue of small generalized eigenvalue problems. On uniform cells there are only finitely many of them, one per reference configuration of a patch (three in one dimension: an interior pair and the two end pairs), by Proposition~\ref{prop:fth-scaling}: $C$ is computed once, and the bound holds for every $K$ and $h$. Other maps could give a smaller $C$; the bound is an upper estimate.

\paragraph{The limit of one level.} The bound is useful only if $C$ is finite, i.e.\ if a function with zero local energy $a_j$ also has zero energy after the splitting. For $m=0$ this holds as soon as the functions of each gate are linearly independent on its plateau, since $a_j$ then vanishes only for $\bm\alpha=0$. For $m\ge1$ it fails: $a_j$ vanishes on the functions with $\mathcal Lu=0$ on the patch (constants for $m=1$, affine functions for $m=2$ in one dimension, all harmonic functions for the Laplacian in several dimensions), but their split pieces do not, so $C$ is infinite. As for one-level domain decomposition methods \citep{ToselliWidlund2005}, the condition number then grows with the number of cells, through smooth global modes (Figure~\ref{fig:fth-coarse}), and a coarse space is needed.

\subsection{Two-level additive Schwarz: the coarse space}\label{sec:fth-coarse}

\begin{figure}[tbp]
\centering
\includegraphics[width=\linewidth]{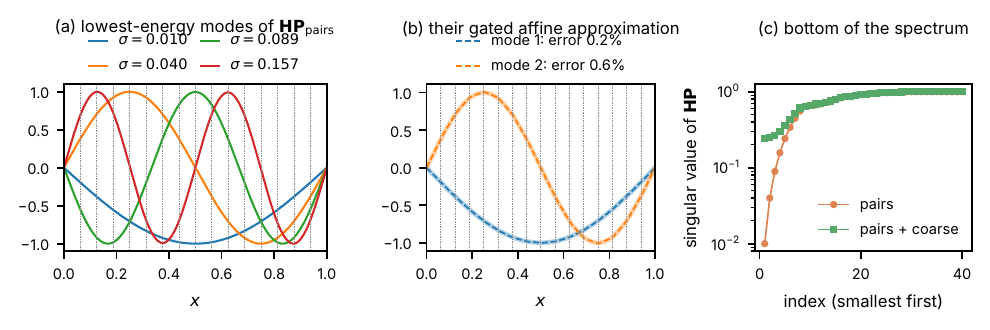}
\caption{Why we need a coarse space (Poisson problem, $K=16$, $M=16$, $\rho^*=0.32$, bias and skip, draw~0). (a) The functions $u_h$ of the right singular vectors of $\mathbf{H}\mathbf{P}_{\mathrm{pairs}}$ for its four smallest singular values: smooth global modes, close to $\sin(j\pi x)$, with $\sigma\approx0.01\,j^2$; dotted lines: cell boundaries. (b) The first two modes (thick) and their best approximation by the gated affine functions of the coarse space (dashed), with the relative $L^2$ error. (c) The 40 smallest nonzero singular values of $\mathbf{H}\mathbf{P}$ with and without the coarse space}\label{fig:fth-coarse}
\end{figure}

As we have seen in the previous section, a stable decomposition needs a coarse space that contains the functions on which the local energies vanish, as in the deflation of \citet{Nicolaides1987} and in spectral coarse spaces \citep{SpillaneEtAl2014}. With the bias and skip connections of Section~\ref{sec:fth-affine}, the gated affine functions are features of the network, and we take them as coarse functions: the $d+1$ functions $\varphi_k$, $\varphi_ky_l$ of every gate (in one dimension, only the combination that vanishes at a Dirichlet end). Without bias and skip, they are replaced by their least-squares fits by the $M$ neurons of the gate. Their coefficient vectors are the columns of a block-diagonal matrix $\bm{\mathcal R}_c^T$, and the coarse space is one more local space in~\eqref{eq:fth-P}, which adds the orthonormal columns $\mathbf{U}_c$ of $\mathbf{H}\bm{\mathcal R}_c^T=\mathbf{U}_c\bm\Sigma_c\mathbf{V}_c^T$ to the frame. Figure~\ref{fig:fth-coarse} shows why these are the right functions. The modes of lowest energy of the one-level method, i.e.\ the right singular vectors of $\mathbf{H}\mathbf{P}_{\mathrm{pairs}}$ for its smallest singular values, are smooth global functions, close to $\sin(j\pi x)$, with singular values that grow like $j^2$, as for the global operator (panel a). On each gate they are nearly affine, so the gated affine functions reproduce them accurately for the four lowest (panel b), and the coarse space lifts the bottom of the spectrum by a few orders of magnitude.

\begin{theorem}[two-level additive Schwarz]\label{thm:fth-coarse}
Let $\bm\Pi_0\bm\alpha$ be a coarse interpolant whose component on every gate depends only on $\bm\alpha_k$, $\tilde{\bm\alpha}=\bm\alpha-\bm\Pi_0\bm\alpha$, $\tilde{\mathbf w}_j=(\mathbf{S}_{k,j}\tilde{\bm\alpha}_k)_{k\in j}$ with the maps of Theorem~\ref{thm:fth-pairs}, and
\[
  \beta=\max_j\sup\frac{a_j(\bm\Pi_0\bm\alpha)}{a_j(\bm\alpha)},\qquad
  C=\max_j\sup\frac{a(\tilde{\mathbf w}_j)}{a_j(\bm\alpha)},
\]
with the suprema over the coefficients of the patch. Then the nonzero eigenvalues of $\mathbf{P}^T\mathbf{G}\mathbf{P}$, $\mathbf{P}=\mathbf{P}_{\mathrm{patches+coarse}}$, lie in $[(\beta+C)^{-1},N_c+1]$, so
\[
  \operatorname{cond}(\mathbf{H}\mathbf{P}_{\mathrm{patches+coarse}})\le\sqrt{(N_c+1)(\beta+C)},\qquad\text{in one dimension}\quad\operatorname{cond}(\mathbf{H}\mathbf{P}_{\mathrm{pairs+coarse}})\le2\sqrt{\beta+C}.
\]
On uniform cells, $\beta$ and $C$ are computed once from the reference configurations and hold for every $K$.
\end{theorem}

\begin{proof} Lemma~\ref{lem:fth-frame}, with $\bm\alpha=\bm\Pi_0\bm\alpha+\sum_j\bm{\mathcal R}_j^T\tilde{\mathbf w}_j$; the coarse space adds one class. Since $\bm\Pi_0\bm\alpha$ is a gated function,~\eqref{eq:fth-split} applies to it and $a(\bm\Pi_0\bm\alpha)=\sum_ja_j(\bm\Pi_0\bm\alpha)\le\beta\,a(\bm\alpha)$; the remainder is split as in Theorem~\ref{thm:fth-pairs}. \hfill$\square$
\end{proof}

The constants are finite when the coarse space contains the functions on which the local energies vanish. In one dimension, if $a_i(\bm\alpha)=0$, the functions of gates $i$ and $i+1$ have zero energy on their plateaus, so for an analytic activation such as tanh they are polynomials of degree below $m$. The same holds for $m=1$ in any dimension. For the Laplacian in several dimensions, these functions are all harmonic; we expect $\beta$ and $C$ to remain finite for random neurons, since a combination of neurons is in general not exactly harmonic, but nearly harmonic combinations can make the constants large (Section~\ref{sec:num-2d}). 

\begin{remark}[non-uniform cells]\label{rem:nonuniform}
Lemma~\ref{lem:fth-frame} and the decompositions in the proofs of Theorems~\ref{thm:fth-pairs} and~\ref{thm:fth-coarse} hold on any mesh; uniform cells are used only to compute the constants. Each quotient in $C$ and $\beta$ involves the coefficients of one patch, the energies on the supports of its gates and the maps $\mathbf{S}_{k,j}$ of these gates, i.e.\ the cells of the patch and the widths of their transitions, which are $\rho$ times the smaller of two neighbouring cells. Scaling all these cells by a common factor leaves each quotient unchanged, so on meshes in which neighbouring cells differ by at most a factor of 2, such as those of Section~\ref{sec:num-adaptive}, there are finitely many configurations, and the bounds hold with the maxima of $C$ and $\beta$ over them.
\end{remark}

\begin{remark}[relation to classical results]\label{rem:classical}
The bounds of this section are those that classical preconditioning theory predicts, for an unusual matrix. For the regression problem, $\mathbf{G}$ is a mass matrix, and block diagonal scaling of a mass matrix is uniformly conditioned, with constants computed element by element \citep{Wathen1987}; here they are computed gate by gate. In one dimension $\mathbf{G}$ is block tridiagonal, hence 2-cyclic, which is why the spectrum of block Jacobi is symmetric about 1 (property A, \citealp{Young1971}). For $m=2$ in strong form, $\mathbf{G}$ discretizes the fourth-order form $\int\Delta u\,\Delta v$. One-level additive Schwarz methods with subdomains of diameter $\ell$ and an overlap proportional to $\ell$ have condition numbers $\operatorname{cond}(\mathbf{P}^T\mathbf{G}\mathbf{P})$ that grow like $\ell^{-2}$ for second-order problems and like $\ell^{-4}$ for fourth-order ones, i.e.\ $\operatorname{cond}(\mathbf{H}\mathbf{P})$ grows by a factor of 4 per doubling of $K$, which is the growth of the support blocks in Section~\ref{sec:num-cond}; the slow modes are the smooth global ones (Figure~\ref{fig:fth-coarse}). A coarse space that contains the kernel of the local problems removes them, and with a generous overlap, here a whole gate, the two-level bound does not depend on the number of subdomains \citep{ToselliWidlund2005}; for fourth-order problems the coarse space must reproduce the linear functions, as in Schwarz methods for the biharmonic problem \citep{Zhang1994}, and this is the role of the gated affine functions.
\end{remark}

\section{Numerical experiments}\label{sec:numerics}

Sections~\ref{sec:fth} and~\ref{sec:bounds} make predictions that can be numerically tested. In particular, each type of preconditioner bounds one end of the spectrum. On uniform cells, the one-level method has a condition number independent of the number of cells for the regression problem, and the two-level method for the Poisson problem, whose loss contains second derivatives. The block Jacobi preconditioner turns the normal equations into a banded system, solved at linear cost. We test these predictions on the regression and Poisson problems in one dimension, and then use the preconditioners in numerical simulation where the theory does not apply as it stands: on graded meshes, for advection--diffusion, and in two dimensions. The experiments are organised around six questions, with one subsection for each.
\begin{itemize}
  \item[Q1.] \emph{Do the preconditioners satisfy the bounds of Section~\ref{sec:bounds}, and which of them are independent of the number of cells?} (Section~\ref{sec:num-cond})
  \item[Q2.] \emph{Are the preconditioned solvers faster than a dense least-squares solve at the same accuracy, and how do they scale?} (Section~\ref{sec:num-solvers})
  \item[Q3.] \emph{For a given number of neurons, does gating change the accuracy?} (Section~\ref{sec:num-accuracy})
  \item[Q4.] \emph{Do the preconditioners remain effective on locally refined cells?} (Section~\ref{sec:num-adaptive})
  \item[Q5.] \emph{What happens for an operator that mixes two derivative orders?} (Section~\ref{sec:num-bl})
  \item[Q6.] \emph{Do the results carry over to two dimensions?} (Section~\ref{sec:num-2d})
\end{itemize}
Except in Section~\ref{sec:num-2d}, all experiments share the following problems, preconditioners, and measures of performance.

\begin{figure}[htbp]
\centering
\includegraphics[width=\linewidth]{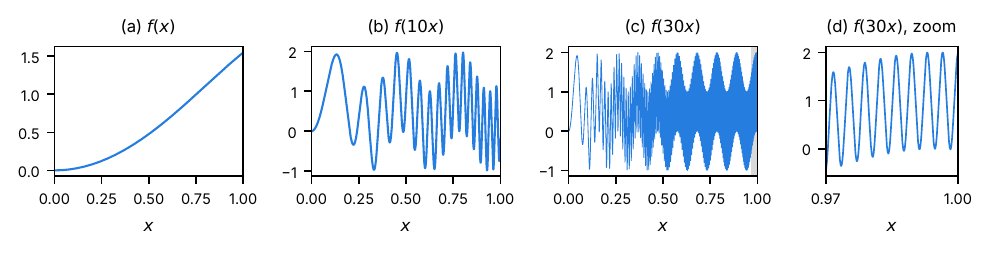}
\caption{The exact solutions $u(x)=f(sx)$, $f(x)=\sin^2x+\sin x^2$. The term $\sin(s^2x^2)$ has local wavelength $\pi/(s^2x)$: $f(10x)$ has about 16 oscillations, and $f(30x)$ about 143, with a wavelength down to $0.0035$ at $x=1$ (d).}\label{fig:num-targets}
\end{figure}

\paragraph{Model problems.}\label{sec:num-setting} On $[0,1]$ we solve the two problems of Section~\ref{sec:fth-problem} (Table~\ref{tab:num-settings}):
\begin{itemize}
  \item the \emph{regression problem} ($m=0$): $u_h$ approximates a target $u$ in the $L^2$ sense, and the loss contains only values of $u_h$;
  \item the \emph{Poisson problem} ($m=2$): $-u_h''\approx g$ in strong form, with the Dirichlet conditions eliminated exactly (Theorem~\ref{thm:fth-dirichlet}); the loss contains second derivatives.
\end{itemize}
The exact solutions are $u(x)=f(sx)$ with $f(x)=\sin^2x+\sin x^2$ and $s=1$, 10 and 30: a smooth function and two chirps, the last with about 143 oscillations (Figure~\ref{fig:num-targets}). The gates must be regular enough, i.e. $C^{m-1}$: we use linear ramps with $\rho=0.1$ for $m=0$, and cosine ramps with $\rho^*=0.32$ for $m=2$. The stencil is drawn once per draw and shared by all gates: $\tau_i\sim\mathcal U(-1,1)$, then $\omega_i\sim\mathcal U(0.5,4)$, with \texttt{numpy.random.default\_rng(seed)} and seeds $0,\dots,4$. 

\begin{table}[htbp]
\centering
\footnotesize
\begin{tabular}{lll}
\toprule
 & regression problem & Poisson problem \\
\midrule
equation, order & $u_h\approx u$, $m=0$ & $-u_h''\approx g$, $m=2$, $u_h(0),u_h(1)$ exact \\
ramps, width & linear, $\rho=0.1$ & cosine $S(t)=\sin^2(\pi t/2)$, $\rho^*=0.32$ \\
\midrule
quadrature & \multicolumn{2}{l}{composite Gauss rule (16-point panels), $\ge 2M$ points per piece, the same reference rule on every piece} \\
stencil & \multicolumn{2}{l}{$\tau_i\sim\mathcal U(-1,1)$, $\omega_i\sim\mathcal U(0.5,4)$, shared by all gates; 5 draws} \\
LSQR & \multicolumn{2}{l}{tolerances $10^{-12}$, at most $10^4$ iterations ($10^5$ in Figure~\ref{fig:num-timing})} \\
\bottomrule
\end{tabular}
\caption{Settings of the experiments.}\label{tab:num-settings}
\end{table}

\paragraph{Preconditioners.} We name the preconditioners of Table~\ref{tab:bounds-summary} by their local spaces (Figure~\ref{fig:bounds-spaces}); in one dimension the patches are the pairs of neighbouring gates. Each gives a frame $\mathbf H\mathbf P$ on which we apply the LSQR solvers:
\begin{itemize}
  \item \emph{none} (\emph{original} in the tables): $\mathbf H$ itself;
  \item \emph{plateau blocks}: one gate per local space, normalized on its plateau (Remark~\ref{rem:fth-plateau}); $\sigma_{\min}\ge1$; regression problem only;
  \item \emph{support blocks}: one gate per local space, normalized on its support, i.e.\ block Jacobi (Section~\ref{sec:fth-single}); $\sigma_{\max}\le\sqrt2$; its banded normal equations are also solved by Cholesky, the \emph{banded solve};
  \item \emph{pairs}: one-level additive Schwarz (Section~\ref{sec:fth-pairs}); $\sigma_{\max}\le\sqrt3$ and, for the regression problem, $\operatorname{cond}(\mathbf H\mathbf P)\le\sqrt{3C}$ for every $K$ (Theorem~\ref{thm:fth-pairs});
  \item \emph{pairs + coarse}: the pairs and the gated affine functions, i.e.\ two-level additive Schwarz (Section~\ref{sec:fth-coarse}); $\sigma_{\max}\le2$ and $\operatorname{cond}(\mathbf H\mathbf P)\le2\sqrt{\beta+C}$ for every $K$ (Theorem~\ref{thm:fth-coarse}).
\end{itemize}

\paragraph{Measures of performance.} We report condition numbers, the ratio of the largest to the smallest nonzero singular value, relative $L^2$ errors, LSQR iterations and times (Appendix~\ref{app:impl}). Values are medians over the 5 draws, except in the tables of the adaptive runs, which show draw~0. Times include the preconditioner but not the assembly of $\mathbf{H}$.

\subsection{Conditioning}\label{sec:num-cond}
Each preconditioner should attain the end of the spectrum from Section~\ref{sec:bounds}. For the regression problem, the condition number of the pairs should not depend on $K$. For the Poisson problem, the condition number of one-level methods should grow like that of a one-level Schwarz method on fourth-order normal equations, $\operatorname{cond}(\mathbf H\mathbf P)\sim h^{-2}$ (Remark~\ref{rem:classical}), and the coarse space should remove this growth. 

\begin{figure}[htbp]
\centering
\includegraphics[width=\linewidth]{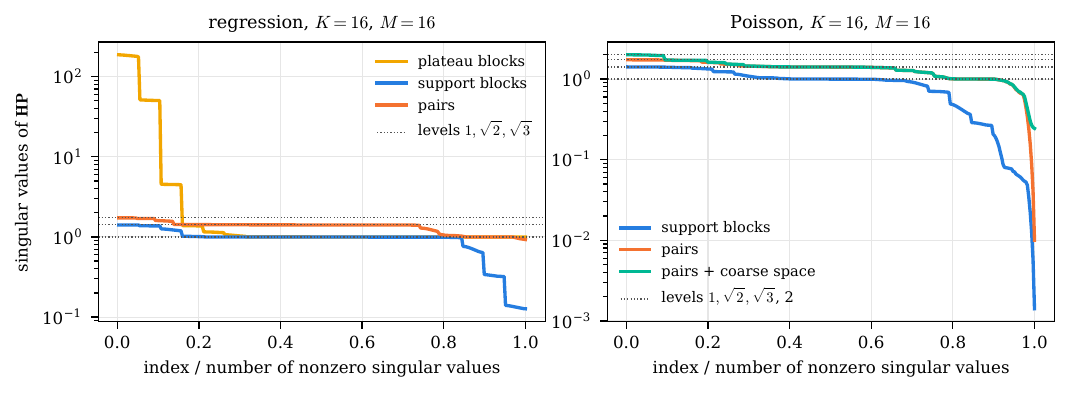}
\caption{Nonzero singular values of $\mathbf{H}\mathbf{P}$, in decreasing order, for $K=16$, $M=16$, bias and skip, draw 0. Left: regression problem, $\rho=0.1$. Right: Poisson problem, $\rho^*=0.32$. Dotted: the upper bounds $1$ (lower bound for the plateau blocks), $\sqrt2$, $\sqrt3$ and $2$ of Section~\ref{sec:bounds}.}\label{fig:num-spectra}
\end{figure}

\begin{figure}[htbp]
\centering
\includegraphics[width=\linewidth]{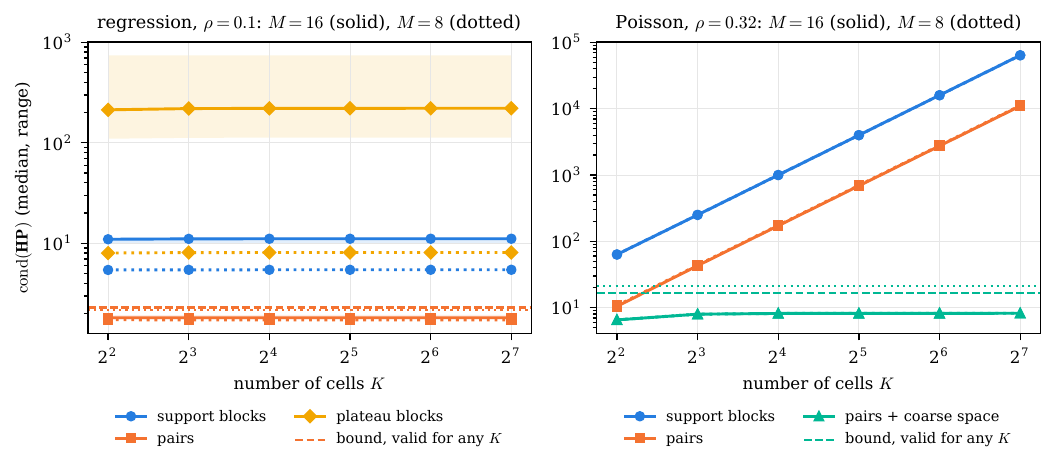}
\caption{Condition numbers against the number of cells $K$ at fixed $M$ and $\rho$, bias and skip: median over 5 draws (markers) and range (band, $M=16$). Solid: $M=16$; dotted: $M=8$. Dashed: the bound of Theorem~\ref{thm:fth-pairs} (left) and Theorem~\ref{thm:fth-coarse} (right), computed once from the reference configurations and valid for every $K$. }\label{fig:num-ksweep}
\end{figure}

We compute all nonzero singular values of $\mathbf H\mathbf P$ for one network, $K=16$ and $M=16$ (Figure~\ref{fig:num-spectra}), and the condition numbers for $K=4,\dots,128$ at fixed $M$ and $\rho$ (Figure~\ref{fig:num-ksweep}). 

\paragraph{Observations.}
\begin{itemize}
  \item \emph{Each preconditioner attains, or nearly attains, the end of the spectrum that it guarantees} (Figure~\ref{fig:num-spectra}): $\sigma_{\min}=1$ for the plateau blocks, and $\sigma_{\max}$ equal to $\sqrt2$, $\sqrt3$ and 2, for the support blocks, the pairs and the pairs + coarse.
  \item \emph{The other end is not controlled without overlap.} The plateau blocks have large singular values, up to 188, and for the Poisson problem the support blocks have small ones, down to $1.4\cdot10^{-3}$. The pairs lift all small singular values except those of a few smooth global modes (Figure~\ref{fig:fth-coarse}), which the coarse space lifts in turn.
  \item \emph{For the regression problem nothing grows with $K$} (Figure~\ref{fig:num-ksweep}, left). All condition numbers are constant, and that of the pairs stays close to 1 (1.8). Even block Jacobi is uniform, since $\mathbf G$ is a mass matrix (Remark~\ref{rem:classical}).
  \item \emph{For the Poisson problem one level grows and two levels do not} (Figure~\ref{fig:num-ksweep}, right). The one-level condition numbers grow by a factor of 4 per doubling of $K$, as predicted; with the coarse space the condition number is constant (8.2).
  \item \emph{The bounds are realistic.} They hold for every $\rho$ and $M$ tested (Appendix~\ref{app:tables}), and overestimate the condition numbers by at most a factor of 4 for $\rho\le0.32$ and $M\le16$. The variation between draws is small, at most 15\%.
\end{itemize}

\paragraph{Answer to Q1.} Yes: every bound holds, within a small factor of the measured values. For the regression problem one level suffices; for the Poisson problem the coarse space is needed, and it makes the conditioning independent of the number of cells. Whether this gives faster solvers is the next question.

\subsection{Complexity of solvers}\label{sec:num-solvers}
The banded solve should cost $O(n)$, but its normal equations are conditioned like the square of the support blocks, which for the Poisson problem grows like $h^{-4}$. The LSQR iterations should grow like $\operatorname{cond}(\mathbf H\mathbf P)$, and level off for the pairs (regression problem) and the pairs + coarse (Poisson problem). 

\begin{figure}[htbp]
\centering
\includegraphics[width=\linewidth]{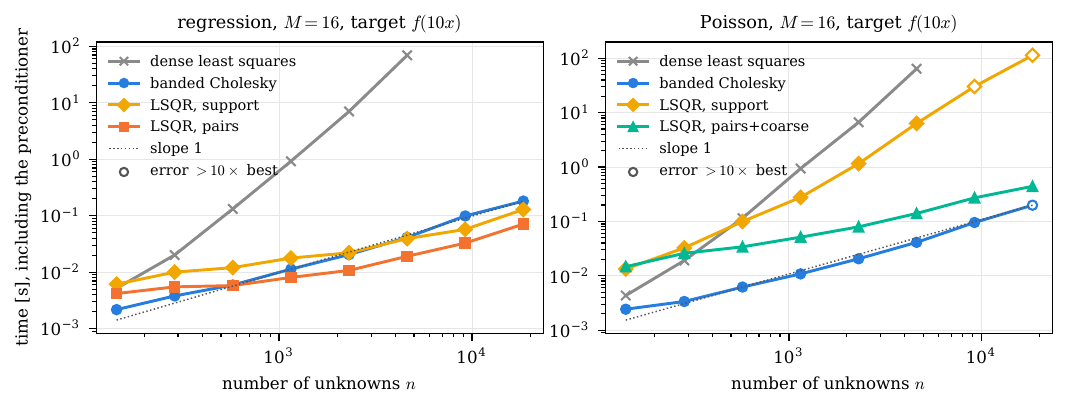}
\caption{Time against the number of unknowns $n=K(M+2)$ for $f(10x)$, $M=16$, $K=8,\dots,1024$, bias and skip, draw 0 (best of three runs, two for $K\ge512$; dense least squares up to $K=256$; LSQR at most $10^5$ iterations). Open markers: error more than 10 times the smallest error of the solvers at that $K$. The dotted line has slope 1.}\label{fig:num-timing}
\end{figure}

For each target we take the network selected in Section~\ref{sec:num-accuracy} ($K=8$, 8 and 64, with $M=32$) and compare dense least squares (an SVD of $\mathbf H\mathbf P_{\mathrm{support}}$), the banded solve (for $m=2$ with one step of iterative refinement), and LSQR with each preconditioner and without one (Table~\ref{tab:num-solvers}). We then follow the solvers for $f(10x)$, $M=16$ and $K=8,\dots,1024$, up to $n=18\,432$ unknowns (Figure~\ref{fig:num-timing}).

\begin{table}[htbp]
\centering
\footnotesize
\begin{tabular}{lllllll}
\toprule
 & \multicolumn{3}{c}{regression problem} & \multicolumn{3}{c}{Poisson problem} \\
\cmidrule(lr){2-4}\cmidrule(lr){5-7}
 & $f(x)$ & $f(10x)$ & $f(30x)$ & $f(x)$ & $f(10x)$ & $f(30x)$ \\
$K\times M$ & $8\times32$ & $8\times32$ & $64\times32$ & $8\times32$ & $8\times32$ & $64\times32$ \\
\midrule
dense least squares & 0.017 & 0.017 & 6.0 & 0.018 & 0.018 & 6.3 \\
banded solve & 0.0082 & 0.0081 & 0.055 & 0.008 & 0.0081 & 0.055 \\
LSQR, support & 0.012 (92) & 0.018 (121) & 0.063 (236) & 0.061 (536) & 0.078 (665) & 1.1 (4680) \\
LSQR, pairs & 0.0084 (18) & 0.011 (29) & 0.017 (30) & 0.013 (50) & 0.014 (55) & 0.19 (423) \\
LSQR, pairs + coarse & -- & -- & -- & 0.029 (51) & 0.024 (55) & 0.10 (131) \\
LSQR, none & 1.1 ($>10^4$) & 1.1 ($>10^4$) & 2.2 ($>10^4$) & 1.2 ($>10^4$) & 1.1 ($>10^4$) & 2.2 ($>10^4$) \\
\midrule
error (dense) & 9.3e-14 & 4.5e-08 & 1.3e-07 & 1.3e-14 & 1.7e-08 & 1.2e-07 \\
error (LSQR, none) & 2.3e-07 & 6.4e-04 & 5.5e-03 & 8.7e-08 & 4.4e-03 & 1.4e+01 \\
\bottomrule
\end{tabular}

\caption{Solvers for the selected networks (bias and skip): time in seconds, including the preconditioner, and LSQR iterations in parentheses; medians over 5 draws. All preconditioned solvers reach the error of the dense solve, except that for $f(x)$ LSQR with the support blocks or the pairs stops between $4\cdot10^{-12}$ and $9\cdot10^{-11}$.}\label{tab:num-solvers}
\end{table}

\paragraph{Observations.}
\begin{itemize}
  \item \emph{The banded solve is the fastest accurate solver.} Its cost grows linearly with the number of unknowns, that of the dense solve like $n^3$.
  \item \emph{The LSQR iterations follow the condition numbers of Section~\ref{sec:num-cond}.} With the pairs for the regression problem and with the pairs + coarse for the Poisson problem, they level off as $K$ grows. With the support blocks for the Poisson problem, they grow with $K$.
  \item \emph{On the finest meshes of the Poisson problem only the two-level method keeps the accuracy.} The normal equations of the banded solve have a condition number above $10^{12}$, and its error is 30 times that of LSQR with the pairs + coarse.
  \item \emph{Without a preconditioner, LSQR never reaches the accuracy of the dense solve.}
\end{itemize}

\paragraph{Answer to Q2.} Yes. The banded solve is the method of choice when accuracy is preserved. On fine meshes, LSQR with the pairs, and with the coarse space for the Poisson problem, takes over, with a number of iterations that levels off and the full accuracy. The next question is whether gating can preserve the accuracy.

\subsection{Accuracy of the gated solver}\label{sec:num-accuracy}

Gating also changes the approximation space, and we expect two effects on the accuracy. First, a given number of neurons $K\cdot M$ can be spread over many small cells with few neurons each, or over a few large cells with many neurons each; which choice is better should depend on the target. Second, every cell carries the same $M$ neurons, only rescaled to the cell. On a small cell the target is close to a polynomial of low degree (its Taylor polynomial), and the local network cannot be more accurate than the best approximation of this polynomial by the $M$ fixed neurons. This gives a floor on the error, which refining the cells does not lower. The gated bias and skip add the constant and linear functions to every cell, so that the first two Taylor terms are reproduced exactly and the floor drops. 

\begin{figure}[htbp]
\centering
\includegraphics[width=\linewidth]{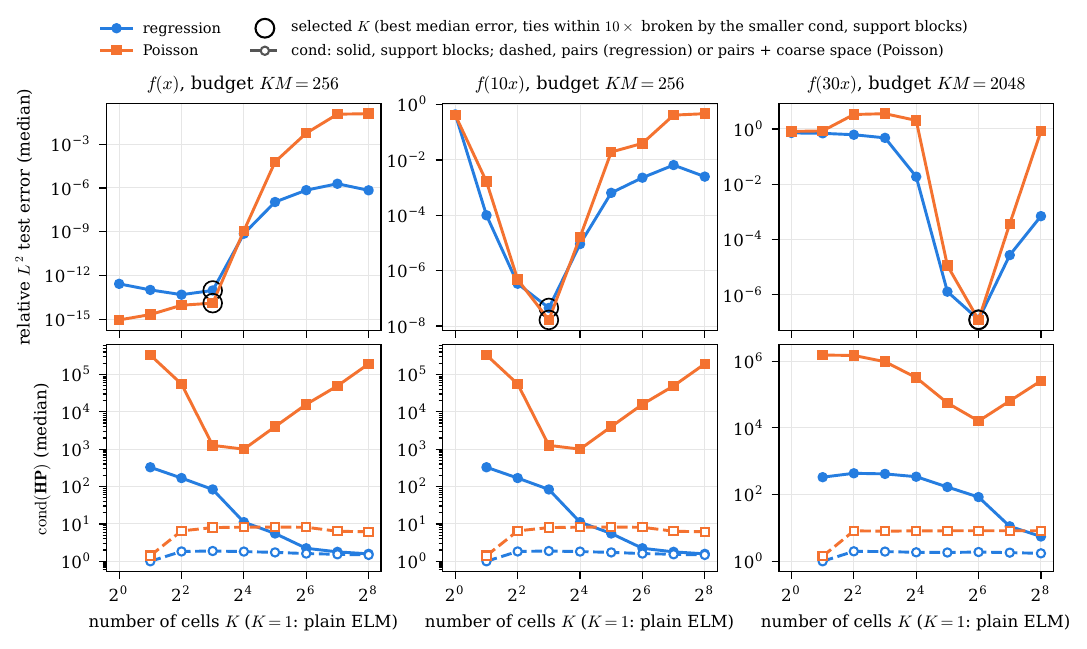}
\caption{Fixed budget $K\cdot M$, bias and skip: median relative error (top) and median condition numbers (bottom; solid: support blocks, dashed: pairs for the regression problem, pairs + coarse space for the Poisson problem) against $K$, for the regression problem ($\rho=0.1$) and the Poisson problem ($\rho^*=0.32$); medians over 5 draws. Circles: the selected $K$; $K=1$ is a plain ELM.}\label{fig:num-budget}
\end{figure}

In our experiments, for each target we fix the number of neurons $K\cdot M$ (256 for $f(x)$ and $f(10x)$, 2048 for $f(30x)$) and vary $K$ (Figure~\ref{fig:num-budget}). We select the $K\ge2$ with the smallest median error; when other values of $K$ give an error within a factor of 10 of it, we take the one with the smallest $\operatorname{cond}(\mathbf{H}\mathbf{P}_{\mathrm{support}})$. We compare the selected networks with the same networks without the gated bias and skip (Table~\ref{tab:num-bias-skip}), and with an ungated ELM made of the same neurons in physical coordinates, with one global bias and skip and the same training points (Table~\ref{tab:num-compare}). The ungated network has no block structure, so it is solved by dense least squares or by LSQR without a preconditioner.

\begin{table}[htbp]
\centering
\footnotesize
\begin{tabular}{lllllll}
\toprule
 & & & \multicolumn{2}{c}{regression problem} & \multicolumn{2}{c}{Poisson problem} \\
\cmidrule(lr){4-5}\cmidrule(lr){6-7}
target & $K$ & $M$ & without & with & without & with \\
\midrule
$f(x)$ & 8 & 32 & 1.8e-11 & 9.3e-14 & 3.3e-12 & 1.2e-14 \\
 & 16 & 16 & 2.3e-06 & 7.3e-10 & 1.5e-03 & 1.1e-09 \\
 & 32 & 8 & 2.0e-03 & 1.1e-07 & 9.1e-01 & 6.2e-05 \\
$f(10x)$ & 8 & 32 & 2.6e-07 & 4.5e-08 & 4.8e-08 & 1.7e-08 \\
 & 16 & 16 & 1.4e-04 & 9.1e-06 & 4.9e-03 & 1.6e-05 \\
 & 32 & 8 & 8.8e-03 & 6.5e-04 & 1.1e+00 & 1.9e-02 \\
$f(30x)$ & 64 & 32 & 6.1e-07 & 1.3e-07 & 8.2e-07 & 1.2e-07 \\
 & 128 & 16 & 1.9e-04 & 2.7e-05 & 2.1e+00 & 3.7e-04 \\
 & 256 & 8 & 9.3e-03 & 7.0e-04 & 2.5e+00 & 8.2e-01 \\
\bottomrule
\end{tabular}

\caption{Relative errors without and with the bias and skip of every gate, for the fixed budgets ($K=$ budget$/M$); medians over 5 draws.}\label{tab:num-bias-skip}\label{tab:trap-bias-skip}\label{tab:pois-bias-skip}
\end{table}

\begin{table}[htbp]
\centering
\footnotesize
\begin{tabular}{llllll}
\toprule
 & & \multicolumn{2}{c}{dense error} & \multicolumn{2}{c}{LSQR error (iterations)} \\
\cmidrule(lr){3-4}\cmidrule(lr){5-6}
 & target & gated & ungated & gated & ungated \\
\midrule
regression & $f(x)$ & 9.3e-14 & 4.0e-13 & 4.7e-12 (18) & 4.3e-07 (8404) \\
 & $f(10x)$ & 4.5e-08 & 1.5e-07 & 4.5e-08 (29) & 9.1e-04 (8967) \\
 & $f(30x)$ & 1.3e-07 & 4.2e-06 & 1.3e-07 (30) & 6.0e-02 ($>10^4$) \\
\midrule
Poisson & $f(x)$ & 1.3e-14 & 2.0e-15 & 1.3e-14 (51) & 2.1e-09 ($>10^4$) \\
 & $f(10x)$ & 1.7e-08 & 4.7e-09 & 1.7e-08 (55) & 3.2e-03 ($>10^4$) \\
 & $f(30x)$ & 1.2e-07 & 3.2e-08 & 1.2e-07 (131) & 4.0e-01 ($>10^4$) \\
\bottomrule
\end{tabular}

\caption{Gated and ungated networks with the same neurons: relative error of the dense solve, and error and iterations of LSQR (pairs for the regression problem, pairs + coarse space for the Poisson problem; none for the ungated network); medians over 5 draws, draw 0 for the ungated LSQR of $f(30x)$.}\label{tab:num-compare}
\end{table}

\paragraph{Observations.}
\begin{itemize}
  \item \emph{Smooth targets favour a few large gates, oscillatory ones more gates} (selected $K$: 8, 8 and 64). Along each budget, the pairs (regression problem) and the pairs + coarse (Poisson problem) stay well conditioned.
  \item \emph{The bias and skip always help}, most for smooth targets with few neurons per gate, where the floor of the stencil dominates.
  \item \emph{Gating does not make the network more accurate, but it makes it solvable.} With the dense solve, the gated network is more accurate for the regression problem and less accurate for the Poisson problem. LSQR reaches the dense error only on the gated networks.
\end{itemize}

\paragraph{Answer to Q3.} No, not systematically. What gating changes is solvability: only the gated network is solved iteratively to the accuracy of the dense solve. The bias and skip are essential, as the floor of the stencil predicts.

\subsection{Adaptive refinement}\label{sec:num-adaptive}

Gated networks are most useful on locally refined cells, where the condition number should stay bounded under refinement (Remark~\ref{rem:nonuniform}).

\begin{figure}[htbp]
\centering
\includegraphics[width=\linewidth]{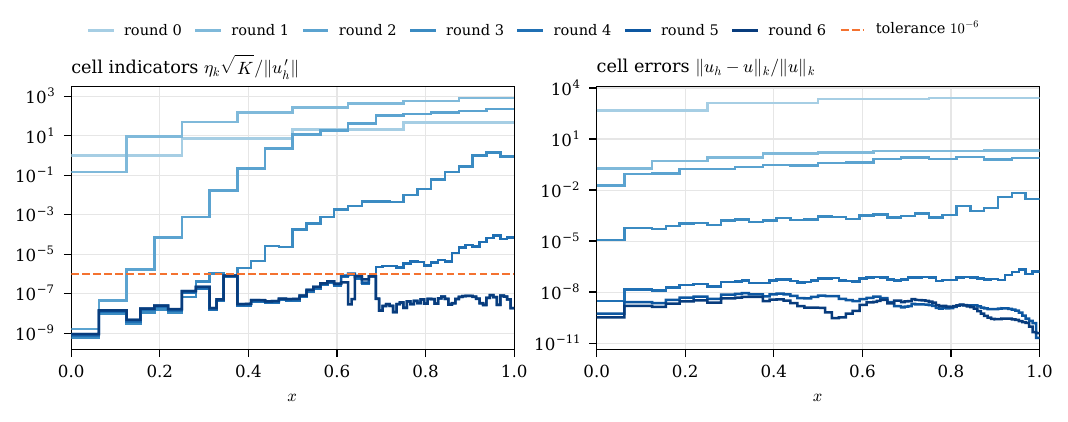}
\caption{Adaptive refinement for the Poisson problem with solution $f(30x)$ (draw~0). Left: indicators $\eta_k\sqrt K/\|u_h'\|$ on each cell after each round, with the tolerance $10^{-6}$. Right: relative cell errors after each round. As expected, since the solution oscillates more and more as we move to the right and the patches are connected to their neighbors, the first iterations get high error on the whole domain. However the indicator based on the PDE residual is able to detect the trend and is able to tell which cells need to be refined at each iteration.}\label{fig:num-adapt-poisson}
\end{figure}

In our experiments, we start from $K=4$ cells with $M=32$. Every new cell has the same stencil rescaled to it, and a transition between cells of different lengths has width $\rho$ times the smaller one. For the regression problem, every cell with relative error above $10^{-8}$ is halved; for the Poisson problem, a cell is halved when the residual estimator $\eta_k=h_k\|g+u_h''\|_{L^2(\text{cell }k)}$ exceeds $10^{-6}\|u_h'\|/\sqrt K$. The refinement stops when no cell is marked. For every round, we use a banded solver and LSQR with the pairs (regression problem) or the pairs + coarse (Poisson problem). Figure~\ref{fig:num-adapt-poisson} shows the rounds for the Poisson problem, draw~0; Tables~\ref{tab:num-adapt-l2} and~\ref{tab:num-adapt-poisson} in the Appendix list them for both problems. 

\paragraph{Observations.}
\begin{itemize}
  \item \emph{Adding cells where the target oscillates fastest pays off.} Starting from 4 cells, in five rounds (regression problem) and six rounds (Poisson problem) we reach errors of about $3\cdot10^{-9}$ with 63 and 72 cells: about as many cells as the uniform networks of Section~\ref{sec:num-solvers} ($K=64$), with errors 40 to 50 times smaller.
  \item \emph{The marking does not affect the preconditioners whose condition number is bounded on uniform cells.} In every round, the condition number stays at 1.8 for the pairs (regression problem) and between 6.5 and 9.0 for the pairs + coarse (Poisson problem), as on uniform cells. 
  \item \emph{The number of LSQR iterations still grows with the number of cells}, although the condition number is bounded, as already observed on uniform cells (Figure~\ref{fig:num-timing}).
\end{itemize}

\paragraph{Answer to Q4.} Yes. Refinement places the cells where they are needed and reaches a much smaller error than uniform cells of the same number, and the preconditioners whose condition number is bounded on uniform cells keep this bound on the refined meshes, as Remark~\ref{rem:nonuniform} predicts.

\subsection{Outside the theory: a boundary layer}\label{sec:num-bl}

The bounds of Section~\ref{sec:bounds} hold for a single derivative order, but the preconditioners are algebraic and apply to any operator. For advection--diffusion, the reference blocks of Proposition~\ref{prop:fth-scaling} depend on the cell P\'eclet number $R/\varepsilon$, since a first derivative brings a factor $R^{-1}$ and a second one $R^{-2}$. The theorems then give a bound for each value of $R/\varepsilon$: the preconditioners should still work, with condition numbers that drift as $R/\varepsilon$ changes with $K$.

We solve
\[
  -\varepsilon u''+u'=0\ \text{ on }(0,1),\qquad u(0)=0,\quad u(1)=1,\qquad u(x)=\frac{e^{(x-1)/\varepsilon}-e^{-1/\varepsilon}}{1-e^{-1/\varepsilon}},
\]
whose solution has a boundary layer of width $\varepsilon$ at $x=1$, for $\varepsilon=10^{-2}$ and $10^{-3}$, with the setting and the coarse space of the Poisson problem: on uniform cells with $M=16$ (Table~\ref{tab:num-bl}) and $M=32$ (Table~\ref{tab:bl-M32}), and with adaptive refinement from $K=4$ cells with $M=32$, using the robust residual estimator $\eta_k=\min(h_k/\sqrt\varepsilon,1)\,\|\varepsilon u_h''-u_h'\|_{L^2(\text{cell }k)}$ with the tolerance $10^{-8}\sqrt\varepsilon\,\|u_h'\|/\sqrt K$ (Tables~\ref{tab:num-bl-adapt} and~\ref{tab:bl-adapt-1e-2}).

\begin{table}[htbp]
\centering
\footnotesize
\resizebox{\linewidth}{!}{\begin{tabular}{rrrrrrrrrr}
\toprule
$\varepsilon$ & $K$ & \multicolumn{2}{c}{banded solve} & \multicolumn{2}{c}{LSQR, support} & \multicolumn{2}{c}{LSQR, pairs + coarse} & cond, support & cond, pairs + coarse \\
 & & error & time [s] & error & its & error & its & & \\
\midrule
$10^{-2}$ & 16 & 6.6e-05 & 0.00 & 6.6e-05 & 169 & 6.6e-05 & 42 & 7.2e+01 & 7.4 \\
$10^{-2}$ & 32 & 9.1e-06 & 0.01 & 9.1e-06 & 295 & 9.1e-06 & 45 & 2.6e+02 & 11.3 \\
$10^{-2}$ & 64 & 2.7e-06 & 0.01 & 2.7e-06 & 714 & 2.7e-06 & 65 & 1.0e+03 & 18.6 \\
$10^{-2}$ & 128 & 1.8e-06 & 0.02 & 1.8e-06 & 2366 & 1.8e-06 & 96 & 4.0e+03 & 29.8 \\
$10^{-2}$ & 256 & 1.6e-06 & 0.05 & 1.6e-06 & 8079 & 1.6e-06 & 127 & 1.6e+04 & 40.6 \\
$10^{-3}$ & 16 & 2.4e+01 & 0.00 & 2.4e+01 & 174 & 2.4e+01 & 34 & 3.6e+01 & 3.5 \\
$10^{-3}$ & 32 & 8.4e+00 & 0.01 & 8.4e+00 & 196 & 8.4e+00 & 38 & 7.1e+01 & 8.6 \\
$10^{-3}$ & 64 & 1.7e-01 & 0.01 & 1.7e-01 & 284 & 1.7e-01 & 41 & 1.9e+02 & 14.7 \\
$10^{-3}$ & 128 & 7.4e-03 & 0.02 & 7.4e-03 & 527 & 7.4e-03 & 43 & 5.1e+02 & 21.1 \\
$10^{-3}$ & 256 & 4.7e-04 & 0.05 & 4.7e-04 & 1410 & 4.7e-04 & 46 & 1.7e+03 & 31.1 \\
\bottomrule
\end{tabular}}
\caption{Boundary layer $-\varepsilon u''+u'=0$ on uniform cells, $M=16$: relative $L^2$ error and time of the banded solve, errors and iterations of LSQR with the support blocks and with the pairs + coarse space, and the condition numbers of both frames; $\rho^*=0.32$, bias and skip, medians over 5 draws. LSQR without preconditioner does not converge in $10^4$ iterations in any case.}\label{tab:num-bl}
\end{table}

\paragraph{Observations.}
\begin{itemize}
  \item \emph{The preconditioners still work.} All block solvers reach the same solution, which LSQR without a preconditioner does not approach, and the one-level iterations grow with $K$ as for the Poisson problem.
  \item \emph{The two-level condition number drifts with the cell P\'eclet number.} It grows mildly when the uniform refinement crosses from the advection- to the diffusion-dominated regime ($\varepsilon=10^{-2}$), and hardly at all when it does not ($\varepsilon=10^{-3}$).
  \item \emph{The floor of the stencil limits the accuracy with 16 neurons per gate, not with 32.} With $M=32$, the error reaches $10^{-14}$ ($\varepsilon=10^{-2}$) and $10^{-10}$ ($\varepsilon=10^{-3}$); the ungated network is more accurate only with $M=16$.
  \item \emph{Refinement resolves the layer with few cells}, to errors of about $10^{-12}$; for $\varepsilon=10^{-3}$, 68 graded cells are more accurate than 128 uniform ones.
\end{itemize}

\paragraph{Answer to Q5.} The preconditioners remain effective. As predicted, the two-level bound is no longer uniform in the number of cells, but the drift is mild. With 16 neurons per gate, the accuracy is limited by the stencil, not by the solver.

\subsection{A two-dimensional example}\label{sec:num-2d}

The theoretical construction and the condition number bounds should hold in any dimension; only the precise constants are not exactly computed.

\begin{figure}[tbp]
\centering
\includegraphics[width=\linewidth]{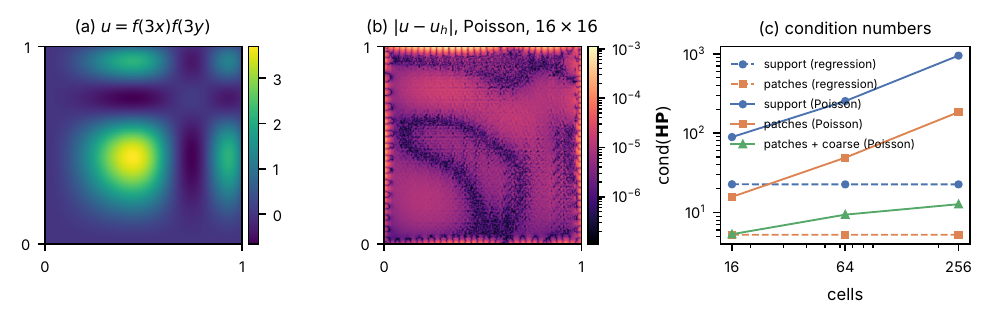}
\caption{Two-dimensional example, draw~0. (a) The solution $u(x,y)=f(3x)f(3y)$. (b) The pointwise error of the Poisson solution on $16\times16$ cells (sparse direct solve with the support blocks). (c) The condition numbers of Table~\ref{tab:num-2d} against the number of cells.}\label{fig:num-2d}
\end{figure}

We perform an experiment on $[0,1]^2$ with $K\times K$ uniform cells, where the gates are products $\varphi_i(x)\varphi_j(y)$ of one-dimensional gates. Every gate contains the same $M=80$ neurons $\sigma\bigl(\omega_n\,\mathbf d_n\cdot(\mathbf y-\bm\tau_n)\bigr)$, with $\bm\tau_n\sim\mathcal U(-1,1)^2$, $\mathbf d_n$ at a uniformly distributed angle and $\omega_n\sim\mathcal U(0.5,4)$, and the gated bias and skip; the training points are tensor products of 8 Gauss points per piece. We take $u(x,y)=f(3x)f(3y)$, for the regression problem and for the Poisson problem with Dirichlet conditions on the whole boundary. The normal equations with the support blocks are solved by a sparse direct factorization, and the frames by LSQR, for 16 to 256 cells, up to $n=21\,248$ unknowns (Table~\ref{tab:num-2d}, Figure~\ref{fig:num-2d}).
This is just a simple experiment that builds on the 1D implementation to show that these preconditioners already work in higher dimensions, the performance on test points was not the main goal, and a dedicated implementation is left for future work.

\begin{table}[htbp]
\centering
\footnotesize
\begin{tabular}{llrlllll}
\toprule
 & cells & $n$ & \multicolumn{3}{c}{condition number} & LSQR its & error \\
\cmidrule(lr){4-6}
 & & & support & patches & patches + coarse & & \\
\midrule
regression & $4\times4$ & 1328 & 22.7 & 5.25 & -- & 70 & 2.2e-03 \\
 & $8\times8$ & 5312 & 22.6 & 5.24 & -- & 78 & 1.6e-04 \\
 & $16\times16$ & 21248 & 22.6 & 5.24 & -- & 80 & 5.6e-05 \\
Poisson & $4\times4$ & 1328 & 89.3 & 15.7 & 5.3 & 81 / 67 & 2.0e-03 \\
 & $8\times8$ & 5312 & 254 & 49.1 & 9.4 & 178 / 112 & 1.6e-04 \\
 & $16\times16$ & 21248 & 950 & 184 & 12.7 & 492 / 174 & 3.1e-05 \\
\bottomrule
\end{tabular}
\caption{Two-dimensional example, $u(x,y)=f(3x)f(3y)$, $M=80$, bias and skip, draw~0: number of unknowns, condition numbers of the frames, LSQR iterations (Poisson: patches / patches + coarse space) and relative $L^2$ error of the sparse direct solve with the support blocks; LSQR reaches the same error to two digits. For 16 and 64 cells, three draws give condition numbers within 12\%.}\label{tab:num-2d}
\end{table}

\paragraph{Observations.}
\begin{itemize}
  \item \emph{The upper bounds hold} and are nearly attained.
  \item \emph{For the regression problem, nothing grows with $K$}, as in one dimension.
  \item \emph{For the Poisson problem, the coarse space removes most of the growth.} The one-level condition numbers grow by a factor of about 3.5 per doubling of $K$; with the coarse space they still grow, but slowly.
  \item \emph{The errors decrease with $h$}, but are larger than in one dimension for a similar number of unknowns.
\end{itemize}

\paragraph{Answer to Q6.} For the regression problem, entirely. For the Poisson problem, the one-level growth and the effect of the coarse space are as in one dimension, but the two-level condition number still grows mildly; Additional optimizations (such as better strategies to impose boundary conditions retaining the original sparsity and a coarse space that captures the nearly harmonic modes) are left for future work.

\section{Discussion}\label{sec:conclusions}

Numerical results convey one principal message: for extreme learning machines, localization is first of all a matter of linear algebra. Gating the neurons with a flat-top partition of unity makes the matrices block sparse and, on uniform cells, assembled from finitely many reference blocks, in any dimension. The preconditioners then follow from the network itself, through local SVD of its blocks, and they behave exactly as classical Schwarz theory predicts: one level suffices for the regression problem; the Poisson problem, whose loss contains second derivatives, needs a coarse space, which the gated bias and skip connections provide at no extra cost. Every constant of the bounds can be computed once, on reference configurations.

Gating does not make a network more accurate for the same budget of neurons, but it makes it more solvable. In practice, the banded solve of block Jacobi is the method of choice on moderate meshes, and LSQR with the pairs, with the coarse space for the Poisson problem, when the number of cells grows, or the cells are refined locally, since its condition number depends neither on the number of cells nor on the refinement.

\paragraph{Limitations.} The constants of the bounds are computed only in one dimension and for one derivative order at a time; on refined meshes they are maxima over finitely many configurations, which we have measured but not computed. In two dimensions the affine coarse space does not capture the nearly harmonic functions on which the local energies of the Laplacian vanish, and for advection--diffusion the reference blocks depend on the cell P\'eclet number; in both cases the condition number for the two-level method still grows mildly with the number of cells. For the loss containing second derivatives (Poisson problem), the one-level support blocks degrade as the cells shrink, which limits the banded solve on fine meshes. Finally, the accuracy of a gated network is limited by the floor of its fixed stencil.

\paragraph{Future work.} (i) \emph{Several dimensions:} the constants on tensor grids, through the symbol of the multilevel block-Toeplitz matrices, and coarse spaces that capture the nearly harmonic modes, such as gated harmonic polynomials. (ii) \emph{Mixed-order problems:} bounds that are uniform in the cell P\'eclet number. (iii) \emph{Adaptivity in the stencil:} since the floor of the stencil, not the cell size, limits the accuracy, refinement in the number of neurons per gate is the natural complement of cell refinement. (iv) \emph{Time-dependent and nonlinear problems,} in which the same block structure appears at every time step or linearized step \citep{TanYueChenJiang2025}; the local SVDs are independent, so the construction of the preconditioners is parallel.

\FloatBarrier
\appendix
\section{The one-dimensional structure}\label{app:structure}

This appendix gives the elementary matrices behind Theorem~\ref{thm:fth-G}, its proof, and the exact treatment of Dirichlet conditions in one dimension, $\Omega=(a,b)$, on uniform cells. Figure~\ref{fig:fth-PE} shows the assembly.

\subsection{Pieces and elementary matrices}\label{sec:fth-mass}\label{sec:structure-reference}

In the reference coordinate $y=(x-m_k)/R$, the gate with linear ramps is
\begin{equation}\label{eq:fth-gate}
  \hat\varphi(y)=\begin{cases}1, & |y|\le\gamma,\\ \frac{1-|y|}{1-\gamma}, & \gamma\le|y|\le1,\\ 0, & |y|\ge1,\end{cases}\qquad \gamma=\frac{1-\rho}{1+\rho},
\end{equation}
with plateau $|y|\le\gamma$; a smooth ramp, such as the cosine ramp, changes only the transitions. For $\rho=1$ the plateaus vanish and the gates are hat functions, the case studied by \citet{Dolean2026SpectralBias}.

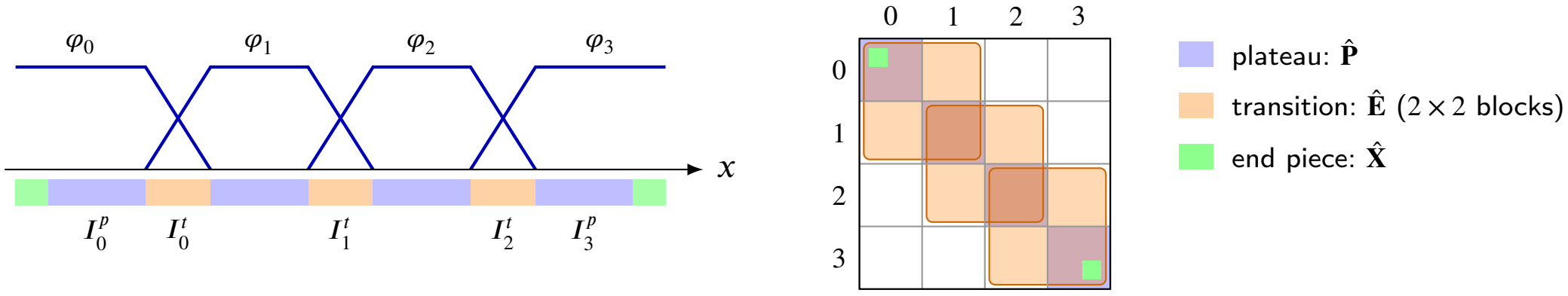
\begin{figure}[tbp]
\centering
\begin{tikzpicture}[>=latex]
  \begin{scope}[x=0.95cm,y=0.9cm]
    \foreach \t in {1.5,3,4.5} \fill[orange!35] (\t-0.3,-0.35) rectangle (\t+0.3,-0.1);
    \foreach \p/\q in {0.3/1.2,1.8/2.7,3.3/4.2,4.8/5.7} \fill[blue!25] (\p,-0.35) rectangle (\q,-0.1);
    \fill[green!35] (0,-0.35) rectangle (0.3,-0.1);
    \fill[green!35] (5.7,-0.35) rectangle (6,-0.1);
    \draw[thick,blue!70!black] (0,1) -- (1.2,1) -- (1.8,0);
    \draw[thick,blue!70!black] (1.2,0) -- (1.8,1) -- (2.7,1) -- (3.3,0);
    \draw[thick,blue!70!black] (2.7,0) -- (3.3,1) -- (4.2,1) -- (4.8,0);
    \draw[thick,blue!70!black] (4.2,0) -- (4.8,1) -- (6,1);
    \draw[->] (-0.1,0) -- (6.35,0) node[right] {$x$};
    \foreach \k/\c in {0/0.6,1/2.25,2/3.75,3/5.4} \node[font=\scriptsize,above] at (\c,1) {$\varphi_{\k}$};
    \node[font=\scriptsize] at (1.5,-0.62) {$I^t_0$};
    \node[font=\scriptsize] at (3,-0.62) {$I^t_1$};
    \node[font=\scriptsize] at (4.5,-0.62) {$I^t_2$};
    \node[font=\scriptsize] at (0.75,-0.62) {$I^p_0$};
    \node[font=\scriptsize] at (5.25,-0.62) {$I^p_3$};
  \end{scope}
  \begin{scope}[xshift=7.4cm,yshift=1.15cm,x=0.55cm,y=0.55cm]
    \foreach \k in {0,...,3} \fill[blue!25] (\k,-\k) rectangle (\k+1,-\k-1);
    \foreach \k in {0,...,2} \fill[orange,fill opacity=0.3,rounded corners=1.5pt] (\k+0.07,-\k-0.07) rectangle (\k+1.93,-\k-1.93);
    \foreach \k in {0,...,2} \draw[orange!80!black,rounded corners=1.5pt] (\k+0.07,-\k-0.07) rectangle (\k+1.93,-\k-1.93);
    \fill[green!45] (0.15,-0.15) rectangle (0.45,-0.45);
    \fill[green!45] (3.55,-3.55) rectangle (3.85,-3.85);
    \draw[black!40,step=1] (0,-4) grid (4,0);
    \draw (0,-4) rectangle (4,0);
    \foreach \k in {0,...,3} {\node[font=\scriptsize,above] at (\k+0.5,0) {$\k$}; \node[font=\scriptsize,left] at (0,-\k-0.5) {$\k$};}
  \end{scope}
  \begin{scope}[xshift=10.2cm,yshift=0.9cm,font=\scriptsize]
    \fill[blue!25] (0,0) rectangle (0.3,0.22); \node[anchor=west] at (0.35,0.11) {plateau: $\hat{\mathbf P}$};
    \fill[orange,fill opacity=0.35] (0,-0.45) rectangle (0.3,-0.23); \node[anchor=west] at (0.35,-0.34) {transition: $\hat{\mathbf E}$ ($2\times2$ blocks)};
    \fill[green!45] (0,-0.9) rectangle (0.3,-0.68); \node[anchor=west] at (0.35,-0.79) {end piece: $\hat{\mathbf X}$};
  \end{scope}
\end{tikzpicture}
\caption{Assembly of $\mathbf{G}^{(m)}$ for $K=4$ gates. Left: the pieces of the interval, coloured by kind. Right: every piece adds its elementary matrix, scaled by $R^{1-2m}$, to the blocks of the gates active on it: a plateau to one diagonal block, a transition to the $2\times2$ blocks of two neighbouring gates, an end piece to the first or last diagonal block. The overlapping transition blocks make $\mathbf{G}^{(m)}$ block tridiagonal.}
\label{fig:fth-PE}
\end{figure}

\paragraph{Pieces.} The interval $(a,b)$ is the union, with disjoint interiors, of three kinds of pieces (Figure~\ref{fig:fth-PE}, left):
\begin{itemize}
  \item the plateaus $I^p_k=[m_k-\gamma R,\,m_k+\gamma R]$, where only $\varphi_k$ is nonzero, and equal to 1;
  \item the transitions $I^t_k=[m_k+\gamma R,\,m_{k+1}-\gamma R]$, $k=0,\dots,K-2$, where only $\varphi_k$ (falling) and $\varphi_{k+1}$ (rising) are nonzero;
  \item the end pieces $I^{\mathrm{first}}=[a,\,m_0-\gamma R]$ and $I^{\mathrm{last}}=[m_{K-1}+\gamma R,\,b]$, where only the first or the last gate is nonzero, and equal to 1. In the reference coordinate they are $-\frac{1+\gamma}2\le y\le-\gamma$ and $\gamma\le y\le\frac{1+\gamma}2$.
\end{itemize}

\paragraph{Elementary matrices.} On each kind of piece we define one matrix on the reference cell, for every order $m$. With $\mathbf{s}(y)=\bigl(\sigma(\omega_i(y-\tau_i))\bigr)_{i=1}^M$ the $M$ activations at $y$ and $\mathbf{s}_m(y)=\frac{d^m}{dy^m}\mathbf{s}(y)$ their $m$-th derivatives,
\begin{gather*}
  \hat{\mathbf P}^{(m)}=\int_{-\gamma}^{\gamma}\mathbf{s}_m\,\mathbf{s}_m^T\,dy,\qquad
  \hat{\mathbf X}^{(m)}_{\mathrm{first}}=\int_{-\frac{1+\gamma}{2}}^{-\gamma}\mathbf{s}_m\,\mathbf{s}_m^T\,dy,\qquad
  \hat{\mathbf X}^{(m)}_{\mathrm{last}}=\int_{\gamma}^{\frac{1+\gamma}{2}}\mathbf{s}_m\,\mathbf{s}_m^T\,dy,\\
  \hat{\mathbf E}^{(m)}=\int_{\gamma}^{1}\hat{\bm\Psi}^{(m)}\bigl(\hat{\bm\Psi}^{(m)}\bigr)^T dy=\begin{bmatrix}\hat{\mathbf E}^{(m)}_{ff}&\hat{\mathbf E}^{(m)}_{fr}\\ \hat{\mathbf E}^{(m)}_{rf}&\hat{\mathbf E}^{(m)}_{rr}\end{bmatrix},\qquad
  \hat{\bm\Psi}(y)=\begin{bmatrix}\hat{\bm\psi}(y)\\ \hat{\bm\psi}(y-1-\gamma)\end{bmatrix}\in\mathbb R^{2M}.
\end{gather*}
$\hat{\mathbf P}^{(m)}$ and $\hat{\mathbf X}^{(m)}$ are $M\times M$; $\hat{\mathbf E}^{(m)}$ is $2M\times2M$, and $\hat{\bm\Psi}$ stacks the falling neurons of a gate over the rising neurons of its right neighbour, at the same point of the transition (the coordinate of cell $k+1$ is $y-1-\gamma$, since $h=(1+\gamma)R$). On a transition the gate has slope $\mp\frac1{1-\gamma}$, so by the Leibniz rule
\[
  \hat{\bm\psi}'=\hat\varphi\,\mathbf{s}_1\mp\frac{\mathbf{s}_0}{1-\gamma},\qquad\hat{\bm\psi}''=\hat\varphi\,\mathbf{s}_2\mp\frac{2\,\mathbf{s}_1}{1-\gamma},
\]
with $-$ on the falling and $+$ on the rising side; the linear gate has kinks, and for $m=2$ derivatives are taken piece by piece. A smooth ramp, such as the cosine ramp used for the Poisson problem, only changes the gate factors. The elementary matrices depend on the activation, the stencil and $\rho$, but neither on $h$ nor on $k$. When $m$ is clear we drop the superscript.

\begin{lemma}[pieces]\label{lem:fth-P}\label{lem:fth-E}\label{lem:fth-Xfirst}\label{lem:fth-Xlast}\label{lem:fth-pieces-m}
For every order $m$, every $h$ and every $k$, with $\bm\Psi_k=\bigl[\begin{smallmatrix}\bm\psi_k\\ \bm\psi_{k+1}\end{smallmatrix}\bigr]$,
\begin{align*}
  \int_{I^p_k}\bm\psi_k^{(m)}\bigl(\bm\psi_k^{(m)}\bigr)^Tdx&=R^{1-2m}\,\hat{\mathbf P}^{(m)}, & \int_{I^t_k}\bm\Psi_k^{(m)}\bigl(\bm\Psi_k^{(m)}\bigr)^Tdx&=R^{1-2m}\,\hat{\mathbf E}^{(m)},\\
  \int_{I^{\mathrm{first}}}\bm\psi_0^{(m)}\bigl(\bm\psi_0^{(m)}\bigr)^Tdx&=R^{1-2m}\,\hat{\mathbf X}^{(m)}_{\mathrm{first}}, & \int_{I^{\mathrm{last}}}\bm\psi_{K-1}^{(m)}\bigl(\bm\psi_{K-1}^{(m)}\bigr)^Tdx&=R^{1-2m}\,\hat{\mathbf X}^{(m)}_{\mathrm{last}},
\end{align*}
and no other gate is nonzero on these pieces. The elementary matrices are symmetric positive semidefinite, and $\hat{\mathbf P}^{(m)}$ is positive definite if and only if the $m$-th derivatives of the $M$ activations are linearly independent on the plateau $|y|\le\gamma$.
\end{lemma}

\begin{proof} With $x=m_k+Ry$, $dx=R\,dy$ and $\frac{d}{dx}=\frac1R\frac{d}{dy}$, so $\psi_{k,i}^{(m)}(x)=R^{-m}\hat\psi_i^{(m)}(y)$ by~\eqref{eq:fth-reference}, and a product of two $m$-th derivatives integrated in $x$ gives $R\cdot R^{-2m}$ times the same integral in $y$. On a plateau and on the end pieces the only active gate is 1, so $\hat{\bm\psi}^{(m)}=\mathbf{s}_m$; on a transition the two active gates give $\hat{\bm\Psi}^{(m)}$. Each elementary matrix is an integral of $\mathbf v\mathbf v^T$, hence positive semidefinite, and $\bm\mu^T\hat{\mathbf P}^{(m)}\bm\mu=\int_{-\gamma}^{\gamma}(\bm\mu^T\mathbf{s}_m)^2dy$ vanishes if and only if $\bm\mu^T\mathbf{s}_m$ vanishes on the plateau. \hfill$\square$
\end{proof}

\paragraph{Proof of Theorem~\ref{thm:fth-G}.} $\mathbf{G}^{(m)}$ is the sum over the pieces of their integrals, placed in the rows and columns of the gates active there, and by Lemma~\ref{lem:fth-P} each is $R^{1-2m}$ times an elementary matrix. An interior gate collects its plateau, the rising half $\hat{\mathbf E}_{rr}$ of its left transition and the falling half $\hat{\mathbf E}_{ff}$ of its right one, which gives $\hat{\mathbf D}$; two neighbours share one transition, which gives $\hat{\mathbf O}=\hat{\mathbf E}_{fr}$. The first gate has an end piece instead of a left transition, i.e.\ $\hat{\mathbf D}+\hat{\mathbf X}_{\mathrm{first}}-\hat{\mathbf E}_{rr}$, and symmetrically for the last gate. \hfill$\square$

\subsection{Boundary conditions}\label{sec:fth-derivatives}\label{sec:structure-bc}

\paragraph{How they enter.} In the Poisson problem~\eqref{eq:fth-poisson} the Dirichlet conditions are imposed exactly. At $a$ only the first gate is nonzero, and it is equal to 1, so $u_h(a)=\mathbf{c}_a^T\bm\alpha_0$ with $\mathbf{c}_a=\mathbf{s}\bigl(-\tfrac{1+\gamma}2\bigr)\in\mathbb R^M$; likewise $u_h(b)=\mathbf{c}_b^T\bm\alpha_{K-1}$ with $\mathbf{c}_b=\mathbf{s}\bigl(\tfrac{1+\gamma}2\bigr)$. Both vectors are independent of $h$ and $K$, and we assume $\mathbf{c}_a,\mathbf{c}_b\ne0$, as for tanh. Inhomogeneous data only shift the right-hand side: writing $\bm\alpha=\bm\alpha_p+\bm\zeta$, with $\bm\alpha_p$ any vector that satisfies the conditions, $\bm\zeta$ ranges over
\[
  V_D=\bigl\{\bm\alpha:\ \mathbf{c}_a^T\bm\alpha_0=0,\ \mathbf{c}_b^T\bm\alpha_{K-1}=0\bigr\},\qquad\dim V_D=KM-2 .
\]
The matrix of the constrained problem is therefore $\mathbf{G}^{(m)}_D=\mathbf{Z}^T\mathbf{G}^{(m)}\mathbf{Z}$, with $\mathbf{Z}$ an orthonormal basis of $V_D$. Equivalently, with $\bm\Pi_D$ the orthogonal projector onto $V_D$, one can work with $\bm\Pi_D\mathbf{G}^{(m)}\bm\Pi_D$, which has the eigenvalues of $\mathbf{G}^{(m)}_D$ and two zeros. Since the conditions act only on the first and the last gate, $\bm\Pi_D=\operatorname{blockdiag}\bigl(\mathbf{I}-\mathbf{e}_a\mathbf{e}_a^T,\mathbf{I},\dots,\mathbf{I},\mathbf{I}-\mathbf{e}_b\mathbf{e}_b^T\bigr)$ with $\mathbf{e}_a=\mathbf{c}_a/\|\mathbf{c}_a\|_2$ and $\mathbf{e}_b=\mathbf{c}_b/\|\mathbf{c}_b\|_2$, and the conditions touch only the end cells.

\begin{figure}[tbp]
\centering
\begin{tikzpicture}[x=0.33cm,y=0.33cm,font=\small]
  \def\blk#1#2#3{\fill[#1] (#3,-#2) rectangle (#3+1,-#2-1);}
  \def\frm#1{\draw[black!30,step=1] (#1,-6) grid (#1+6,0); \draw (#1,-6) rectangle (#1+6,0);}
  \node[anchor=east] at (-0.2,-3) {$\bm\Pi_D\mathbf{G}^{(m)}\bm\Pi_D=R^{1-2m}\left(\rule[-1.05cm]{0pt}{2.1cm}\right.$};
  \foreach \r in {0,...,5} {\blk{black!35}{\r}{\r}}
  \foreach \r/\c in {0/1,1/2,2/3,3/4,4/5} {\blk{black!15}{\r}{\c}\blk{black!15}{\c}{\r}}
  \frm{0}
  \node at (3,-7) {$\mathbf{T}_K(\hat{\mathbf D},\hat{\mathbf O})$};
  \node at (7,-3) {$+$};
  \begin{scope}[shift={(8,0)}]
    \blk{green!45}{0}{0}\blk{green!45}{5}{5}
    \frm{0}
    \node at (3,-7) {$\mathbf{B}$};
  \end{scope}
  \node at (15,-3) {$+$};
  \begin{scope}[shift={(16,0)}]
    \blk{red!55}{0}{0}\blk{red!30}{0}{1}\blk{red!30}{1}{0}
    \blk{red!55}{5}{5}\blk{red!30}{4}{5}\blk{red!30}{5}{4}
    \frm{0}
    \node at (3,-7) {$\mathbf{B}^D$};
  \end{scope}
  \node[anchor=west] at (22.2,-3) {$\left.\rule[-1.05cm]{0pt}{2.1cm}\right)$};
  \node[anchor=west,align=left,font=\footnotesize] at (24.2,-3) {$\mathbf{B}$: end piece instead\\ \ \ of a transition\\[2pt] $\mathbf{B}^D$: rank $\le2$ at each end,\\ \ \ removes $\mathbf{c}_a$, $\mathbf{c}_b$};
\end{tikzpicture}
\caption{Block structure with Dirichlet conditions, for $K=6$ gates (blocks of size $M\times M$): the block-Toeplitz part, the end-cell correction $\mathbf{B}$ and the Dirichlet correction $\mathbf{B}^D$. None of the three depends on $h$.}
\label{fig:fth-blocks}
\end{figure}
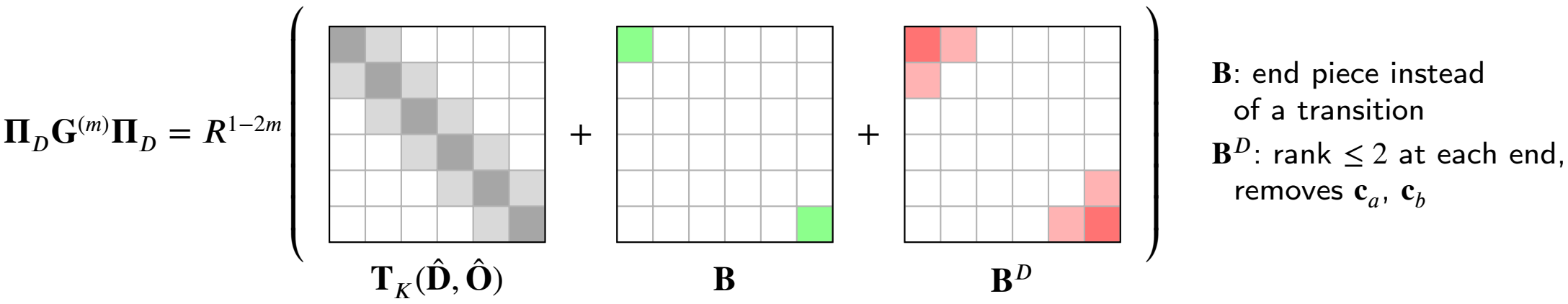

\begin{theorem}[boundary conditions]\label{thm:fth-dirichlet}
Let $K\ge2$ and $\mathbf{A}=\mathbf{T}_K(\hat{\mathbf D}^{(m)},\hat{\mathbf O}^{(m)})+\mathbf{B}^{(m)}$, the bracket in~\eqref{eq:fth-main}. For every $m$ and every $h$,
\begin{equation}\label{eq:fth-dirichlet}
  \bm\Pi_D\,\mathbf{G}^{(m)}\bm\Pi_D=R^{\,1-2m}\bigl(\mathbf{T}_K(\hat{\mathbf D}^{(m)},\hat{\mathbf O}^{(m)})+\mathbf{B}^{(m)}+\mathbf{B}^D\bigr),
\end{equation}
where the Dirichlet correction $\mathbf{B}^D=\bm\Pi_D\mathbf{A}\bm\Pi_D-\mathbf{A}$ is independent of $h$, vanishes outside the blocks of the gates $0,1$ and $K-2,K-1$, and has rank at most 2 at each end (Figure~\ref{fig:fth-blocks}).
\end{theorem}

\begin{proof} $\bm\Pi_D$ does not depend on $h$, so multiplying~\eqref{eq:fth-main} by $\bm\Pi_D$ on both sides gives~\eqref{eq:fth-dirichlet}. $\bm\Pi_D$ differs from the identity only in the blocks of the gates $0$ and $K-1$, by rank-one terms, and $\mathbf{A}$ is block tridiagonal; this gives the support and the rank of $\mathbf{B}^D=-(\mathbf{I}-\bm\Pi_D)\mathbf{A}\bm\Pi_D-\mathbf{A}(\mathbf{I}-\bm\Pi_D)$. \hfill$\square$
\end{proof}

The correction removes one direction from each end block, so it is as large as these blocks, and a perturbation argument would say little. Interlacing does better: $\mathbf{G}^{(m)}_D$ is the compression of $\mathbf{G}^{(m)}$ to a subspace of codimension 2, so by Cauchy's theorem $\lambda_i(\mathbf{G}^{(m)})\le\lambda_i(\mathbf{G}^{(m)}_D)\le\lambda_{i+2}(\mathbf{G}^{(m)})$, and imposing the conditions does not increase the condition number. For $m\ge1$ with the bias this says nothing at the bottom of the spectrum, where $\mathbf{G}^{(m)}$ is singular; this is why the bounds of Section~\ref{sec:bounds} work with the preconditioned matrices directly.

\section{Implementation and additional results}\label{app:tables}\label{app:poisson-uniform}

\subsection{Implementation details}\label{app:impl}

Condition numbers are computed without a dense SVD, by a Lanczos iteration on the normal operator with banded factorizations, and agree with dense SVDs to within a relative $5\cdot10^{-5}$ in every case we checked. For the frames of the pairs, the zero singular values are discarded with the relative threshold $10^{-10}$; with the factored frame of Section~\ref{sec:fth-single} they are separated from the others by more than ten orders of magnitude, also for $M=32$. Test errors are relative discrete $L^2$ errors on 8193 equispaced points; the errors of Table~\ref{tab:num-final} and of the adaptive runs are computed with 12 Gauss points on subintervals of length at most $1/2048$, and the $H^1$ error uses $\|v\|_{H^1}^2=\|v\|^2+\|v'\|^2$. All runs use Python~3.13 with NumPy~2.5 and SciPy~1.18 (dense least squares by \texttt{numpy.linalg.lstsq}; banded Cholesky and LSQR from \texttt{scipy.linalg} and \texttt{scipy.sparse.linalg}) on two cores of an Intel Core i7-1365U at 1.8\,GHz with 32\,GB of memory. The code assembles $\mathbf{H}$ from the elementary pieces of Appendix~\ref{app:structure} (plateau, transition and end pieces) instead of evaluating the features gate by gate; a comparison with a direct evaluation gives the same iteration counts and errors at an assembly cost 23 to 280 times lower, a direct check of Theorem~\ref{thm:fth-Gm}. In two dimensions (Section~\ref{sec:num-2d}) the ramps are those of the one-dimensional problems; the Dirichlet condition cannot be eliminated exactly and is imposed by boundary rows weighted by $h^{-3}$, which keeps the factor $R^{2-2m}$ common to all rows, and the normal equations with the support blocks are solved by a sparse Cholesky factorization. One script per experiment generates every figure and table.

\subsection{Additional tables and figures}

\begin{figure}[htbp]
\centering
\includegraphics[width=\linewidth]{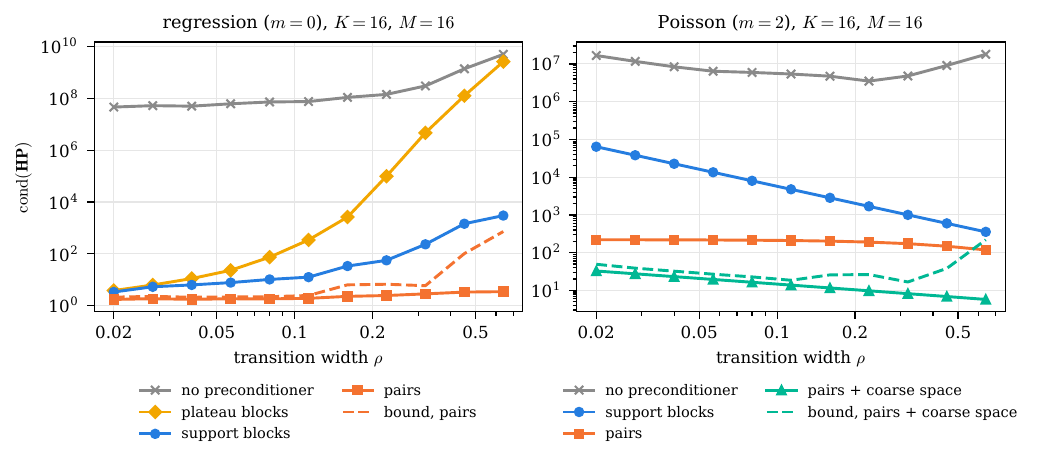}
\caption{Condition numbers against the transition width $\rho$ ($K=16$, $M=16$, bias and skip, draw 0), with the computable bound of Theorem~\ref{thm:fth-pairs} (left) and Theorem~\ref{thm:fth-coarse} (right), dashed.}\label{fig:num-rho}
\end{figure}

Figure~\ref{fig:num-rho} and Tables~\ref{tab:trap-sweep-bs} and~\ref{tab:pois-sweep-bs} complete Section~\ref{sec:num-cond}: $K=16$, $M=4$, 8, 16 and 32, five transition widths $\rho$, with the bias and skip of every gate. In every row the bound of Theorem~\ref{thm:fth-pairs} or~\ref{thm:fth-coarse} holds. Two patterns stand out.
\begin{itemize}
  \item \emph{Wide transitions hurt the regression problem and help the Poisson problem.} For the regression problem the plateau blocks degrade quickly with $\rho$, since $\mathbf{T}$ in Remark~\ref{rem:fth-plateau} collects what the transitions amplify, and the support blocks more slowly, through the cancellation of neighbouring gates on their shared transition; the pairs stay between 1.5 and 2.8 for $\rho\le0.32$. For the Poisson problem the support blocks improve with $\rho$, because the transitions dominate the second derivatives.
  \item \emph{For the Poisson problem only the coarse space removes the smooth modes.} The pairs alone stay between $1.2\cdot10^2$ and $2.6\cdot10^2$ for every $\rho$ and $M$, and the rows $M=8$, 16 and 32 nearly coincide: the worst modes are the smooth modes of Figure~\ref{fig:fth-coarse}, which the overlap does not handle and more neurons do not change. With the coarse space the pairs drop to between 5 and 23.
\end{itemize}
The bounds are least sharp for $M=32$ and wide transitions (up to a factor of 10 at $\rho=0.32$).

\begin{table}[htbp]
\centering
\footnotesize
\begin{tabular}{llrrrrr}
\toprule
$\rho$ & $M$ & original & plateau & support & pairs & bound $\sqrt{3C}$ \\
\midrule
0.04 & 4 & $4.7{\cdot}10^{2}$ & 1.5 & 1.3 & 1.5 & 1.8 \\
 & 8 & $5.7{\cdot}10^{4}$ & 2.7 & 2.1 & 1.6 & 1.9 \\
 & 16 & $5.0{\cdot}10^{7}$ & 11 & 6.3 & 1.7 & 2.1 \\
 & 32 & $1.4{\cdot}10^{12}$ & $2.7{\cdot}10^{2}$ & 11 & 1.7 & 2.1 \\
\addlinespace
0.08 & 4 & $6.3{\cdot}10^{2}$ & 2.8 & 1.7 & 1.6 & 1.8 \\
 & 8 & $1.1{\cdot}10^{5}$ & 6.4 & 4.2 & 1.7 & 2.2 \\
 & 16 & $7.3{\cdot}10^{7}$ & 74 & 10 & 1.8 & 2.2 \\
 & 32 & $2.3{\cdot}10^{12}$ & $7.9{\cdot}10^{3}$ & 41 & 1.8 & 3.3 \\
\addlinespace
0.16 & 4 & $9.4{\cdot}10^{2}$ & 10 & 2.9 & 1.7 & 2.2 \\
 & 8 & $2.2{\cdot}10^{5}$ & 17 & 11 & 2.0 & 2.3 \\
 & 16 & $1.1{\cdot}10^{8}$ & $2.6{\cdot}10^{3}$ & 34 & 2.3 & 6.3 \\
 & 32 & $1.7{\cdot}10^{12}$ & $4.5{\cdot}10^{6}$ & $3.2{\cdot}10^{2}$ & 1.9 & 6.8 \\
\addlinespace
0.32 & 4 & $2.5{\cdot}10^{3}$ & 61 & 3.6 & 1.7 & 6.5 \\
 & 8 & $3.6{\cdot}10^{5}$ & $8.8{\cdot}10^{2}$ & 27 & 2.5 & 4.4 \\
 & 16 & $3.0{\cdot}10^{8}$ & $4.7{\cdot}10^{6}$ & $2.3{\cdot}10^{2}$ & 2.8 & 5.9 \\
 & 32 & $1.2{\cdot}10^{12}$ & $4.4{\cdot}10^{8}$ & $1.1{\cdot}10^{4}$ & 2.7 & 27 \\
\addlinespace
0.64 & 4 & $1.6{\cdot}10^{4}$ & $1.6{\cdot}10^{4}$ & 18 & 2.2 & 12 \\
 & 8 & $1.1{\cdot}10^{6}$ & $3.7{\cdot}10^{6}$ & $1.3{\cdot}10^{2}$ & 6.1 & 54 \\
 & 16 & $5.0{\cdot}10^{9}$ & $2.6{\cdot}10^{9}$ & $3.0{\cdot}10^{3}$ & 3.5 & $7.3{\cdot}10^{2}$ \\
 & 32 & $1.9{\cdot}10^{12}$ & $1.5{\cdot}10^{10}$ & $2.8{\cdot}10^{6}$ & 31 & $4.5{\cdot}10^{2}$ \\
\bottomrule
\end{tabular}

\caption{Regression problem ($m=0$, linear ramps), $K=16$, with the bias and skip of every gate: $\operatorname{cond}(\mathbf{H})$ and $\operatorname{cond}(\mathbf{H}\mathbf{P})$ for the plateau blocks, the support blocks and the pairs, and the bound of Theorem~\ref{thm:fth-pairs} for the pairs; one draw of the stencil.}\label{tab:trap-sweep-bs}
\end{table}

\begin{table}[htbp]
\centering
\footnotesize
\begin{tabular}{llrrrrrr}
\toprule
 & & & \multicolumn{2}{c}{support blocks} & \multicolumn{2}{c}{pairs} & \\
\cmidrule(lr){4-5}\cmidrule(lr){6-7}
$\rho$ & $M$ & original & alone & + coarse & alone & + coarse & bound $2\sqrt{\beta+C}$ \\
\midrule
0.04 & 4 & $3.0{\cdot}10^{4}$ & $1.7{\cdot}10^{4}$ & 16 & $2.6{\cdot}10^{2}$ & 17 & 24 \\
 & 8 & $5.3{\cdot}10^{4}$ & $2.3{\cdot}10^{4}$ & 21 & $2.2{\cdot}10^{2}$ & 23 & 32 \\
 & 16 & $8.4{\cdot}10^{6}$ & $2.3{\cdot}10^{4}$ & 21 & $2.2{\cdot}10^{2}$ & 23 & 32 \\
 & 32 & $9.5{\cdot}10^{11}$ & $2.3{\cdot}10^{4}$ & 21 & $2.2{\cdot}10^{2}$ & 23 & 32 \\
\addlinespace
0.08 & 4 & $1.1{\cdot}10^{4}$ & $6.0{\cdot}10^{3}$ & 12 & $2.4{\cdot}10^{2}$ & 12 & 18 \\
 & 8 & $1.8{\cdot}10^{4}$ & $8.0{\cdot}10^{3}$ & 15 & $2.1{\cdot}10^{2}$ & 16 & 22 \\
 & 16 & $6.0{\cdot}10^{6}$ & $8.0{\cdot}10^{3}$ & 15 & $2.1{\cdot}10^{2}$ & 16 & 23 \\
 & 32 & $2.2{\cdot}10^{12}$ & $8.0{\cdot}10^{3}$ & 15 & $2.1{\cdot}10^{2}$ & 16 & 94 \\
\addlinespace
0.16 & 4 & $3.8{\cdot}10^{3}$ & $2.2{\cdot}10^{3}$ & 8.5 & $2.2{\cdot}10^{2}$ & 9.0 & 12 \\
 & 8 & $1.1{\cdot}10^{4}$ & $2.8{\cdot}10^{3}$ & 11 & $2.0{\cdot}10^{2}$ & 12 & 15 \\
 & 16 & $4.7{\cdot}10^{6}$ & $2.8{\cdot}10^{3}$ & 11 & $2.0{\cdot}10^{2}$ & 12 & 26 \\
 & 32 & $1.0{\cdot}10^{12}$ & $2.8{\cdot}10^{3}$ & 38 & $2.0{\cdot}10^{2}$ & 12 & 39 \\
\addlinespace
0.32 & 4 & $1.4{\cdot}10^{3}$ & $8.0{\cdot}10^{2}$ & 6.3 & $1.7{\cdot}10^{2}$ & 6.5 & 13 \\
 & 8 & $2.5{\cdot}10^{4}$ & $1.0{\cdot}10^{3}$ & 7.6 & $1.7{\cdot}10^{2}$ & 8.2 & 12 \\
 & 16 & $4.8{\cdot}10^{6}$ & $1.0{\cdot}10^{3}$ & 33 & $1.7{\cdot}10^{2}$ & 8.2 & 17 \\
 & 32 & $2.2{\cdot}10^{12}$ & $1.0{\cdot}10^{3}$ & $6.7{\cdot}10^{2}$ & $1.7{\cdot}10^{2}$ & 8.2 & 57 \\
\addlinespace
0.64 & 4 & $6.1{\cdot}10^{2}$ & $3.3{\cdot}10^{2}$ & 5.2 & $1.4{\cdot}10^{2}$ & 5.4 & 13 \\
 & 8 & $2.1{\cdot}10^{4}$ & $3.6{\cdot}10^{2}$ & 11 & $1.2{\cdot}10^{2}$ & 5.8 & 20 \\
 & 16 & $1.8{\cdot}10^{7}$ & $3.6{\cdot}10^{2}$ & $2.2{\cdot}10^{2}$ & $1.2{\cdot}10^{2}$ & 5.8 & $2.2{\cdot}10^{2}$ \\
 & 32 & $2.0{\cdot}10^{12}$ & $1.8{\cdot}10^{5}$ & $2.1{\cdot}10^{5}$ & $1.2{\cdot}10^{2}$ & 23 & $1.0{\cdot}10^{3}$ \\
\bottomrule
\end{tabular}

\caption{Poisson problem ($m=2$, cosine ramps, Dirichlet conditions), $K=16$, with the bias and skip of every gate: $\operatorname{cond}(\mathbf{H})$, $\operatorname{cond}(\mathbf{H}\mathbf{P})$ for the support blocks and the pairs, each without and with the coarse space, and the bound of Theorem~\ref{thm:fth-coarse} for the pairs with the coarse space; one draw of the stencil. The plateau blocks are not defined here (Remark~\ref{rem:fth-plateau}): the gated bias, and for $m=2$ the skip, have vanishing second derivative on the plateau.}\label{tab:pois-sweep-bs}
\end{table}

\begin{figure}[htbp]
\centering
\includegraphics[width=0.9\linewidth]{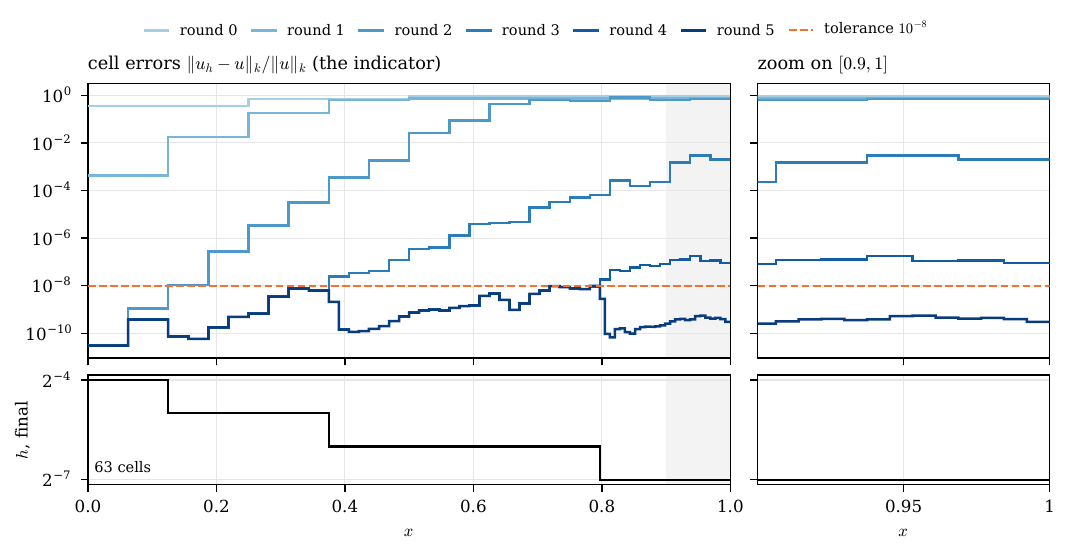}
\caption{Adaptive refinement for the regression problem with target $f(30x)$ (draw~0): relative error on each cell after each round, with the tolerance $10^{-8}$ (top), and the final cell lengths (bottom); right, zoom on $[0.9,1]$.}\label{fig:num-adapt-l2}
\end{figure}

The remaining tables and Figure~\ref{fig:num-adapt-l2} complete Sections~\ref{sec:num-accuracy}--\ref{sec:num-bl}: the floors of the reference stencil (Table~\ref{tab:trap-floors}); the $L^2$ and $H^1$ errors for $f(30x)$ (Table~\ref{tab:num-final}); the rounds of the adaptive refinement of Section~\ref{sec:num-adaptive} (Tables~\ref{tab:num-adapt-l2} and~\ref{tab:num-adapt-poisson}, Figure~\ref{fig:num-adapt-l2}); and, for the boundary layer, the uniform cells with $M=32$ neurons per gate (Table~\ref{tab:bl-M32}) and the adaptive refinement for $\varepsilon=10^{-3}$ and $10^{-2}$ (Tables~\ref{tab:num-bl-adapt} and~\ref{tab:bl-adapt-1e-2}).

Table~\ref{tab:num-final} compares, for $f(30x)$, the uniform gated network ($K=64$, $M=32$), the ungated network with the same neurons and the adaptive network of Section~\ref{sec:num-adaptive}. Since $\|u'\|\approx735$ and $\|u\|\approx0.95$, the $H^1$ error is essentially the error of the derivative, and shows whether a network oscillates between the training points. It ranks the networks as the $L^2$ error does: the gated network is the more accurate for the regression problem and the ungated one for the Poisson problem, and the adaptive networks, with 20 to 35\% more columns, are the most accurate in both norms.

\begin{table}[htbp]
\centering
\footnotesize
\begin{tabular}{llll}
\toprule
 & $1$ & $y$ & $y^2$ \\
\midrule
$M=16$ & 6.4e-06 & 9.2e-06 & 5.9e-05 \\
$M=16$, bias and skip & 9.7e-16 & 6.4e-16 & 1.8e-06 \\
$M=32$ & 8.3e-11 & 2.5e-10 & 2.6e-09 \\
$M=32$, bias and skip & 2.4e-15 & 6.5e-15 & 1.1e-10 \\
\bottomrule
\end{tabular}

\caption{Floors of the reference stencil: relative $L^2$ errors on $[-1,1]$ of the best approximation of $1$, $y$ and $y^2$ by the $M$ reference neurons, without and with bias and skip; medians over the draws.}\label{tab:trap-floors}
\end{table}

\begin{table}[htbp]
\centering
\footnotesize
\begin{tabular}{lllllll}
\toprule
 & \multicolumn{3}{c}{regression problem} & \multicolumn{3}{c}{Poisson problem} \\
\cmidrule(lr){2-4}\cmidrule(lr){5-7}
network & columns & $L^2$ error & $H^1$ error & columns & $L^2$ error & $H^1$ error \\
\midrule
gated, $K=64$ & 2176 & 1.3e-07 & 2.3e-06 & 2174 & 1.2e-07 & 8.1e-07 \\
ungated & 2050 & 3.9e-06 & 5.8e-05 & 2048 & 3.2e-08 & 5.1e-08 \\
adaptive & 2618 & 2.0e-09 & 4.5e-08 & 2922 & 2.3e-09 & 2.3e-09 \\
\bottomrule
\end{tabular}

\caption{$f(30x)$: number of columns and relative errors of the uniform gated network selected by the fixed budget ($K=64$, $M=32$), of the same neurons without gates, and of the final adaptive network; medians over 5 draws.}\label{tab:num-final}\label{tab:trap-final}\label{tab:pois-final}
\end{table}

\begin{table}[htbp]
\centering
\footnotesize
\begin{tabular}{llllllll}
\toprule
 & & & \multicolumn{2}{c}{banded solve} & \multicolumn{3}{c}{LSQR} \\
\cmidrule(lr){4-5}\cmidrule(lr){6-8}
round & cells & error & $\operatorname{cond}(\mathbf{H}\mathbf{P}_{\mathrm{support}})$ & time [s] & $\operatorname{cond}(\mathbf{H}\mathbf{P}_{\mathrm{pairs}})$ & iters & time [s] \\
\midrule
0 & 4 & 7.5e-01 & 7.3e+01 & 0.006 & 1.8 & 15 & 0.010 \\
1 & 8 & 5.7e-01 & 7.3e+01 & 0.008 & 1.8 & 19 & 0.009 \\
2 & 16 & 3.8e-01 & 7.3e+01 & 0.018 & 1.8 & 19 & 0.012 \\
3 & 30 & 6.4e-04 & 7.3e+01 & 0.023 & 1.8 & 24 & 0.017 \\
4 & 50 & 4.0e-08 & 7.3e+01 & 0.046 & 1.8 & 29 & 0.021 \\
5 & 63 & 3.2e-09 & 7.3e+01 & 0.051 & 1.8 & 31 & 0.023 \\
\bottomrule
\end{tabular}

\caption{Adaptive refinement for the regression problem with target $f(30x)$, draw~0: for every round, the number of cells and the relative error on $[0,1]$; $\operatorname{cond}(\mathbf{H}\mathbf{P}_{\mathrm{support}})$ and the time of the banded solve; $\operatorname{cond}(\mathbf{H}\mathbf{P}_{\mathrm{pairs}})$, the iterations and the time of LSQR (times without the assembly of $\mathbf{H}$).}\label{tab:num-adapt-l2}
\end{table}

\begin{table}[htbp]
\centering
\footnotesize
\begin{tabular}{llllllll}
\toprule
 & & & \multicolumn{2}{c}{banded solve} & \multicolumn{3}{c}{LSQR} \\
\cmidrule(lr){4-5}\cmidrule(lr){6-8}
round & cells & error & $\operatorname{cond}(\mathbf{H}\mathbf{P}_{\mathrm{support}})$ & time [s] & $\operatorname{cond}(\mathbf{H}\mathbf{P}_{\mathrm{pairs+coarse}})$ & iters & time [s] \\
\midrule
0 & 4 & 1.8e+03 & 5.5e+02 & 0.005 & 6.5 & 26 & 0.015 \\
1 & 8 & 1.5e+00 & 5.5e+02 & 0.008 & 8.0 & 41 & 0.019 \\
2 & 16 & 4.8e-01 & 1.0e+03 & 0.016 & 8.2 & 57 & 0.028 \\
3 & 30 & 1.3e-03 & 4.0e+03 & 0.035 & 8.4 & 85 & 0.056 \\
4 & 51 & 6.0e-08 & 1.5e+04 & 0.047 & 9.0 & 128 & 0.114 \\
5 & 71 & 3.9e-09 & 3.1e+04 & 0.062 & 9.0 & 156 & 0.162 \\
6 & 72 & 2.3e-09 & 3.3e+04 & 0.061 & 9.0 & 161 & 0.199 \\
\bottomrule
\end{tabular}

\caption{Adaptive refinement for the Poisson problem with solution $f(30x)$, draw~0: as Table~\ref{tab:num-adapt-l2}, with LSQR on the pairs and the coarse space.}\label{tab:num-adapt-poisson}
\end{table}

\begin{table}[htbp]
\centering
\footnotesize
\resizebox{\linewidth}{!}{\begin{tabular}{rrrrrrrrrr}
\toprule
$\varepsilon$ & $K$ & \multicolumn{2}{c}{banded solve} & \multicolumn{2}{c}{LSQR, support} & \multicolumn{2}{c}{LSQR, pairs + coarse} & cond, support & cond, pairs + coarse \\
 & & error & time [s] & error & its & error & its & & \\
\midrule
$10^{-2}$ & 16 & 3.2e-11 & 0.02 & 3.2e-11 & 1286 & 3.2e-11 & 59 & 1.3e+03 & 7.4 \\
$10^{-2}$ & 32 & 1.3e-12 & 0.03 & 1.4e-12 & 2280 & 1.3e-12 & 68 & 1.3e+03 & 11.3 \\
$10^{-2}$ & 64 & 1.4e-13 & 0.06 & 2.3e-10 & 2325 & 1.4e-13 & 92 & 1.3e+03 & 18.5 \\
$10^{-2}$ & 128 & 5.3e-14 & 0.12 & 1.9e-09 & 3829 & 1.3e-13 & 133 & 4.0e+03 & 29.6 \\
$10^{-3}$ & 16 & 1.9e-02 & 0.02 & 1.9e-02 & 1261 & 1.9e-02 & 40 & 2.4e+03 & 7.2 \\
$10^{-3}$ & 32 & 4.5e-06 & 0.03 & 4.5e-06 & 1559 & 4.5e-06 & 45 & 1.7e+03 & 10.3 \\
$10^{-3}$ & 64 & 7.3e-09 & 0.06 & 8.0e-09 & 2269 & 8.8e-09 & 51 & 1.4e+03 & 14.7 \\
$10^{-3}$ & 128 & 1.5e-10 & 0.12 & 1.6e-10 & 2967 & 1.3e-10 & 64 & 1.3e+03 & 21.1 \\
\bottomrule
\end{tabular}}
\caption{Boundary layer on uniform cells, $M=32$: as Table~\ref{tab:num-bl}.}\label{tab:bl-M32}
\end{table}

\begin{table}[htbp]
\centering
\footnotesize
\begin{tabular}{llllllll}
\toprule
 & & & \multicolumn{2}{c}{banded solve} & \multicolumn{3}{c}{LSQR} \\
\cmidrule(lr){4-5}\cmidrule(lr){6-8}
round & cells & error & $\operatorname{cond}(\mathbf{H}\mathbf{P}_{\mathrm{support}})$ & time [s] & $\operatorname{cond}(\mathbf{H}\mathbf{P}_{\mathrm{pairs+coarse}})$ & iters & time [s] \\
\midrule
0 & 4 & 2.5e+01 & 2.4e+03 & 0.005 & 2.4 & 23 & 0.015 \\
1 & 8 & 8.9e+00 & 1.8e+03 & 0.010 & 4.2 & 30 & 0.016 \\
2 & 16 & 1.9e-02 & 1.2e+03 & 0.021 & 7.2 & 35 & 0.021 \\
3 & 32 & 4.5e-06 & 8.0e+02 & 0.028 & 10.3 & 42 & 0.030 \\
4 & 64 & 7.3e-09 & 6.2e+02 & 0.056 & 14.7 & 48 & 0.047 \\
5 & 67 & 1.4e-10 & 6.2e+02 & 0.060 & 21.1 & 60 & 0.070 \\
6 & 68 & 2.8e-12 & 6.2e+02 & 0.060 & 30.9 & 66 & 0.082 \\
\bottomrule
\end{tabular}

\caption{Adaptive refinement for the boundary layer, $\varepsilon=10^{-3}$, $M=32$, draw~0: as Table~\ref{tab:num-adapt-l2}, with LSQR on the pairs and the coarse space.}\label{tab:num-bl-adapt}
\end{table}

\begin{table}[htbp]
\centering
\footnotesize
\begin{tabular}{llllllll}
\toprule
 & & & \multicolumn{2}{c}{banded solve} & \multicolumn{3}{c}{LSQR} \\
\cmidrule(lr){4-5}\cmidrule(lr){6-8}
round & cells & error & $\operatorname{cond}(\mathbf{H}\mathbf{P}_{\mathrm{support}})$ & time [s] & $\operatorname{cond}(\mathbf{H}\mathbf{P}_{\mathrm{pairs+coarse}})$ & iters & time [s] \\
\midrule
0 & 4 & 2.9e-07 & 7.2e+02 & 0.010 & 3.2 & 30 & 0.014 \\
1 & 7 & 8.2e-10 & 3.8e+02 & 0.008 & 5.0 & 43 & 0.019 \\
2 & 9 & 1.4e-11 & 3.7e+02 & 0.010 & 7.4 & 53 & 0.046 \\
3 & 10 & 1.2e-12 & 4.5e+02 & 0.011 & 11.2 & 58 & 0.045 \\
\bottomrule
\end{tabular}

\caption{Adaptive refinement for the boundary layer, $\varepsilon=10^{-2}$, $M=32$, draw~0: as Table~\ref{tab:num-bl-adapt}.}\label{tab:bl-adapt-1e-2}
\end{table}

\section*{Declaration of competing interest}
The authors declare that they have no known competing financial interests or personal relationships that could have appeared to influence the work reported in this paper.

\section*{Funding}
D.E.~De Falco and F.~Calabrò are members of the INdAM research group GNCS (Gruppo Nazionale per il Calcolo Scientifico).

\section*{Data and code availability}
The code that generates every table and figure of this paper is available from the corresponding author on request.

\section*{Declaration of generative AI and AI-assisted technologies in the writing process}
During the preparation of this work the authors used Claude (Anthropic) to edit and restructure the manuscript, to re-implement and check the numerical experiments and to debug code. After using these tools, the authors reviewed and edited the content as needed and take full responsibility for the content of the published article.

\printcredits

\bibliographystyle{cas-model2-names}
\bibliography{references}

\end{document}